\documentclass[11pt,a4paper]{article}
\usepackage[margin=23mm,top=22mm,bottom=22mm,footskip=11mm]{geometry}
\usepackage{amsmath,amssymb,amsfonts,float,indentfirst,booktabs,microtype,tikz}
\allowdisplaybreaks

\newtheorem{theo}{Theorem}[section]
\newtheorem{conj}[theo]{Conjecture}
\newtheorem{prob}[theo]{Problem}
\newtheorem{lem}[theo]{Lemma}
\newtheorem{obs}[theo]{Observation}
\newtheorem{coro}[theo]{Corollary}
\newtheorem{prop}[theo]{Proposition}

\def\qed{\hfill \rule{4pt}{7pt}}
\def\pf{\noindent {\it Proof.} }

\begin{document}

\title{Cubic graphs without a $2$-bisection}
\author{Qing Cui\footnote{E-mail:
cui@nuaa.edu.cn.}\\
\\
School of Mathematics\\
Nanjing University of Aeronautics and Astronautics\\
Nanjing 210016, P.R. China}
\date{}

\maketitle{}

\begin{abstract}
A bisection of a graph is a partition of its vertex set into two sets of
equal cardinality. A bisection is called a $2$-bisection if each part
induces a subgraph of maximum degree at most one. In this paper, we
give a complete characterization of connected cubic graphs admitting
no $2$-bisection. Apart from the Petersen graph, these graphs form two
infinite families with exactly three and nine bridges, respectively.
Every maximum matching leaves exactly two vertices unmatched in the
first family and exactly four in the second.

The Ban--Linial conjecture states that every connected bridgeless
cubic graph other than the Petersen graph admits a $2$-bisection.
Esperet, Mazzuoccolo and Tarsi further conjectured that the same
holds if bridgelessness is replaced by the existence of a perfect
matching. Liu and Frijio recently gave computer-assisted proofs of
the former and the latter conjectures, respectively. As a first
application of our characterization, we give a purely combinatorial
proof of both conjectures.

Ando conjectured that every cubic graph admits a bisection whose two
parts induce isomorphic subgraphs. Abreu et al.\ further conjectured
that these subgraphs can be chosen to be linear forests and asked
whether each component can have order at most four. Solganik et al.\
recently settled both conjectures and answered the question affirmatively.
As a second application, we determine, for every connected cubic
graph $G$, the least integer $k$ for which $G$ admits a bisection
into isomorphic induced linear forests whose components have order
at most $k$. This minimum is four if and only if $G$ is the Petersen
graph and three if and only if $G$ belongs to one of the two infinite
families described above. In the latter case, each forest can be
chosen to contain exactly one component of order three. This answers
two further questions and proves a conjecture of Solganik et al.
\end{abstract}

\hspace{10pt}{\bf Keywords:} cubic graph, bisection, perfect matching, linear forest

\hspace{10pt}{\bf Mathematics Subject Classification:} 05C15, 05C70, 05C51

\newpage

\section{Introduction}

All graphs in this paper are undirected. Unless otherwise stated,
they are finite and simple, that is, they have no loops or parallel edges.
When describing a graph family we identify isomorphic graphs.
For a graph $G$, we write $V(G)$ and $E(G)$ for its vertex set and
edge set, and $|G|=|V(G)|$ for its order. We denote the edge with
ends $x,y$ by $xy$. For $v\in V(G)$ let $N_G(v)$ be the set of its
neighbors and let $d_G(v)$ be its degree. For $S\subseteq V(G)$,
$G[S]$ is the graph on $S$ containing all edges of $G$ with both
ends in $S$. Put $G-S=G[V(G)\setminus S]$, $G-v=G-\{v\}$ and
$N_G(S)=(\bigcup_{v\in S}N_G(v))\setminus S$. An edge \emph{leaves}
$S$ if it has exactly one end in $S$. For a subgraph $H$ of $G$,
we write $G-H$ for $G-V(H)$. For $D\subseteq E(G)$ we write
$G-D$ for the graph obtained by deleting the edges of $D$, and
$G-e$ for $G-\{e\}$ when $e$ is an edge. We write $G+xy$ or
$G+e$ for the addition of an edge $e=xy$ between existing vertices.
We omit the subscript $G$ when there is no ambiguity.

We write $K_{s,t}$ for the complete bipartite graph with parts of orders $s$ and $t$.
We use $P_n$, $C_n$ and $K_n$ to denote the path, the cycle and the complete
graph of order $n$, respectively. A path $v_1\ldots v_n$ has its vertices
listed in order and has length $n-1$. Its vertices other than
the ends are its \emph{internal vertices}. An \emph{isolated edge}
is a component consisting of a single edge. We write $H_1\cup H_2$ for the
disjoint union of $H_1$ and $H_2$, and $tH$ for the disjoint union of $t$
copies of $H$, where $0H=\emptyset$ is the graph with no vertices.
We write $[k]=\{1,2,\ldots,k\}$ for a positive integer $k$.

The \emph{girth} of a graph containing a cycle is the length of a
shortest cycle. A graph is \emph{cubic} if all its vertices have degree three, and
\emph{subcubic} if its maximum degree is at most three.
A partition $(A,B)$ of $V(G)$ consists of two disjoint sets whose union
is $V(G)$; either set may be empty. We may regard $A$ and $B$ as the
color classes of a vertex $2$-coloring; adjacent vertices may have
the same color. An edge is \emph{monochromatic}
if its ends have the same color. The partition \emph{cuts} an edge
if its ends have different colors. The \emph{monochromatic components} are
the components of $G[A]$ and $G[B]$, including isolated vertices.
A partition $(A,B)$ is a \emph{bisection} if $|A|=|B|$.
A bisection is \emph{isomorphic} if $G[A]\cong G[B]$.
In the 1990s, Ando proposed the following conjecture, which was recorded
by Abreu et al.~\cite{AGLM19}.

\begin{conj}{\rm(Ando, see~\cite{AGLM19})}\label{conj1.1}
Every cubic graph admits an isomorphic bisection.
\end{conj}

A \emph{linear forest} is a graph each component of which is a path,
where an isolated vertex is regarded as a path of order one.
Abreu et al.~\cite{AGLM19} proposed the following strengthening of
Ando's conjecture, known as the \emph{Strong Ando Conjecture}.

\begin{conj}{\rm(Abreu et al.~\cite{AGLM19})}\label{conj1.2}
Every cubic graph $G$ admits a bisection $(A,B)$ such that $G[A]$ and
$G[B]$ are isomorphic linear forests.
\end{conj}

For a positive integer $k$, a bisection $(A,B)$ of a graph $G$ is called a
\emph{$k$-bisection} if each component of $G[A]$ and $G[B]$ has order at most $k$.
The vertices of the Petersen graph are the two-element subsets of $[5]$,
with two vertices adjacent if and only if they are disjoint.
As observed by Abreu et al.~\cite{AGLM19}, the Petersen graph has no isomorphic
$3$-bisection, but it has a bisection in which both parts induce
$P_4\cup P_1$. This led them to ask the following question.

\begin{prob}{\rm(Abreu et al.~\cite{AGLM19})}\label{prob1.3}
Does every cubic graph $G$ admit a $4$-bisection $(A,B)$ such that
$G[A]$ and $G[B]$ are isomorphic linear forests?
\end{prob}

Abreu et al.~\cite{AGLM19} verified that Problem~\ref{prob1.3} has an
affirmative answer for all cubic graphs of order at most $32$.
Among the $34$ connected cubic graphs of order at most $32$ having no
$2$-bisection, all except the Petersen graph admit a $3$-bisection into
isomorphic linear forests. In 2021, Das, Pokrovskiy and Sudakov~\cite{DPS21}
proved Conjecture~\ref{conj1.1} for all sufficiently large connected cubic
graphs. As pointed out in~\cite{DPS21}, their argument also proves
Conjecture~\ref{conj1.2} for sufficiently large connected cubic graphs
of girth at least $15$.
Recently, Liu~\cite{Li26} answered Problem~\ref{prob1.3} affirmatively for
bridgeless cubic graphs. Solganik et al.~\cite{SYMIS26} subsequently
proved that every cubic graph admits a $4$-bisection into two
isomorphic linear forests, thereby answering Problem~\ref{prob1.3}
affirmatively and proving Conjectures~\ref{conj1.1} and~\ref{conj1.2}.

We prove the following result as an application of our characterization
of connected cubic graphs without a $2$-bisection.

\begin{theo}\label{theo1.4}
Let $G$ be a connected cubic graph other than the Petersen graph.
Then $G$ admits a bisection $(A,B)$ such that
\begin{align*}
 G[A]\cong G[B]\cong aP_1\cup bP_2\cup cP_3,
\end{align*}
where $a,b$ are nonnegative integers and $c\in\{0,1\}$.
\end{theo}

Applying Theorem~\ref{theo1.4} componentwise and using
$P_4\cup P_1$ on both sides of each copy of the Petersen graph gives
another affirmative answer to Problem~\ref{prob1.3} and proves
Conjectures~\ref{conj1.1} and~\ref{conj1.2}. Indeed the balances
add, and the isomorphisms on the components combine to give an
isomorphism of the two induced forests.

A \emph{bridge} is an edge whose deletion increases the number of
components. A graph is \emph{bridgeless} if it has no bridge.
A \emph{matching} is a set of pairwise vertex-disjoint edges. It is
\emph{perfect} if it covers every vertex. A partition is \emph{external}
if each vertex has at least as many neighbors in the other part as
in its own. In a cubic graph this allows at most one neighbor in the
same part, so an external bisection is precisely a $2$-bisection.

Ban and Linial~\cite{BL16} conjectured that every connected cubic graph
other than the Petersen graph admits a $2$-bisection. Esperet,
Mazzuoccolo and Tarsi~\cite{EMT17} found infinitely many counterexamples,
all with bridges and without a perfect matching. The following version
is known as the Ban--Linial conjecture.

\begin{conj}{\rm(Ban and Linial~\cite{BL16})}\label{conj1.5}
Every connected bridgeless cubic graph other than the Petersen graph
admits a $2$-bisection.
\end{conj}

To see the relation between Conjectures~\ref{conj1.1} and~\ref{conj1.5},
let $(A,B)$ be a partition of the vertex set of a cubic graph $G$.
Write $e(S)=|E(G[S])|$ for $S\subseteq V(G)$ and let $e(A,B)$ count
the edges leaving $A$. Summing the degrees in $A$ and in $B$ gives
$3|A|=2e(A)+e(A,B)$ and $3|B|=2e(B)+e(A,B)$, respectively.
Subtracting, we obtain
\begin{align}\label{eqn1}
  2(e(A)-e(B))=3(|A|-|B|).
\end{align}
In a $2$-bisection the two parts thus induce equally many isolated
edges and equally many isolated vertices, so they are isomorphic~\cite{AGLM19}.
Together with the bisection of the Petersen graph described above, this shows that
Conjecture~\ref{conj1.5} implies both Ando conjectures and an affirmative
answer to Problem~\ref{prob1.3} for bridgeless cubic graphs. The
counterexamples in~\cite{EMT17}, however, have isomorphic $3$-bisections
but no $2$-bisections~\cite{AGLM19}.

For related results on bisections of cubic and subcubic graphs,
see~\cite{AGLM18,AGLM19,CL19,CL20,LHLL26,Ze22}.
Liu~\cite{Li26} proved Conjecture~\ref{conj1.5} and extended it to
loopless cubic multigraphs.

There are two natural relaxations of a $2$-bisection. Esperet,
Mazzuoccolo and Tarsi~\cite{EMT17} proved that every cubic graph has a
bisection into two linear forests whose components have order at most
three. The two forests need not be isomorphic. Alternatively, a
\emph{$2$-quasi-bisection} is a partition $(A,B)$ with
$\bigl||A|-|B|\bigr|\leq 2$ in which each monochromatic component
has order at most two.

\begin{conj}{\rm(Ban and Linial~\cite{BL16}; Esperet, Mazzuoccolo and Tarsi~\cite{EMT17})}\label{conj1.6}
Every cubic graph admits a $2$-quasi-bisection.
\end{conj}

For earlier partial results on Conjecture~\ref{conj1.6},
see~\cite{DN25,LHLZ26,THLZ26}. Mamleev and Shapko~\cite{MS26} proved
that every subcubic graph of even order admits a $2$-quasi-bisection.
Independently, Hao, Luo and M\'a\v{c}ajov\'a~\cite{HLM26} proved this
for all subcubic graphs.

By Petersen's theorem~\cite{Pe91}, every bridgeless cubic graph
has a perfect matching. Esperet, Mazzuoccolo and Tarsi~\cite{EMT17}
proposed the following strengthening of Conjecture~\ref{conj1.5}.

\begin{conj}{\rm(Esperet, Mazzuoccolo and Tarsi~\cite{EMT17})}\label{conj1.7}
If a connected cubic graph other than the Petersen graph has a
perfect matching, then it admits a $2$-bisection.
\end{conj}

Frijio~\cite{Fr26} proved Conjecture~\ref{conj1.7}
for loopless cubic multigraphs. His main theorem
also allows vertices of degree one and guarantees that every edge
incident with such a vertex crosses the cut.

It remains to determine which connected cubic graphs without a
perfect matching admit no $2$-bisection. Esperet, Mazzuoccolo and
Tarsi~\cite{EMT17} and Abreu et al.~\cite{AGLM19} constructed
infinite families of such graphs. Apart from the Petersen graph, all connected cubic
graphs of order at most $32$ without a $2$-bisection in the
enumeration of Abreu et al.~\cite{AGLM19} have exactly three
bridges. This leads to the following problem.

\begin{prob}\label{prob1.8}
Characterize the connected cubic graphs without a $2$-bisection.
\end{prob}

Problem~\ref{prob1.8} is closely related to two questions of
Solganik et al.~\cite{SYMIS26}. Following their terminology, we call a bisection
\emph{strong} if the two parts induce isomorphic linear forests,
and write $B^*(G)$ for the least integer $k$ for which $G$ admits
a strong $k$-bisection. In this notation, their result states that
$B^*(G)\leq 4$ for every cubic graph $G$. They posed the following
two problems and conjecture.

\begin{prob}{\rm(Solganik et al.~\cite{SYMIS26})}\label{prob1.9}
Determine all connected cubic graphs $G$ with $B^*(G)=4$.
\end{prob}

\begin{conj}{\rm(Solganik et al.~\cite{SYMIS26})}\label{conj1.10}
The Petersen graph is the only connected cubic graph $G$ with $B^*(G)=4$.
\end{conj}

\begin{prob}{\rm(Solganik et al.~\cite{SYMIS26})}\label{prob1.11}
Determine all connected cubic graphs $G$ with $B^*(G)=3$.
\end{prob}

For connected cubic graphs other than the Petersen graph,
Theorem~\ref{theo1.4} lowers the bound of Solganik et al.~\cite{SYMIS26}
from four to three and ensures that at most one component in each
part has order three. Since the Petersen graph has
no isomorphic $3$-bisection, this answers Problem~\ref{prob1.9} and
proves Conjecture~\ref{conj1.10}.

By~\eqref{eqn1}, every $2$-bisection of a cubic graph is strong.
Thus, for a connected cubic graph $G$ other than the Petersen graph,
Theorem~\ref{theo1.4} implies that $B^*(G)=3$ if and only if $G$ has
no $2$-bisection.
This reduces Problem~\ref{prob1.11} to Problem~\ref{prob1.8}.

We denote by $\nu(G)$ the maximum size of a matching of $G$.
The \emph{deficiency} of $G$ is $|G|-2\nu(G)$. In Section~2 we
construct two families $\mathcal F_3$ and $\mathcal F_9$ of connected
cubic graphs. The subscripts indicate the numbers of bridges.
Our main result is the following.

\begin{theo}\label{theo1.12}
A connected cubic graph $G$ has no $2$-bisection if and only if
$G$ is the Petersen graph or $G\in\mathcal F_3\cup\mathcal F_9$.
The graphs in $\mathcal F_3$ and $\mathcal F_9$ have deficiency
two and four, respectively.
\end{theo}

The smallest graph in $\mathcal F_9$ has order $46$, which explains
why this family does not appear in the enumeration up to order $32$.

Suppose that a connected cubic graph $G$ other than the Petersen
graph has no $2$-bisection. By Theorem~\ref{theo1.12},
$G\in\mathcal F_3\cup\mathcal F_9$. Thus $G$ has at least three
bridges, which proves Conjecture~\ref{conj1.5}. Moreover, $G$ has
deficiency two or four and hence has no perfect matching. This
proves Conjecture~\ref{conj1.7}.

Together with Theorem~\ref{theo1.4} and the known result for the
Petersen graph, Theorem~\ref{theo1.12} determines $B^*(G)$ for every
connected cubic graph $G$.

\begin{coro}\label{coro1.13}
For every connected cubic graph $G$,
\begin{align*}
 B^*(G)=
 \begin{cases}
 1,&\text{if $G$ is bipartite},\\
 2,&\text{if $G$ is nonbipartite, $G\notin\mathcal F_3\cup\mathcal F_9$ and $G$ is not the Petersen graph},\\
 3,&\text{if $G\in\mathcal F_3\cup\mathcal F_9$},\\
 4,&\text{if $G$ is the Petersen graph}.
 \end{cases}
\end{align*}
\end{coro}

In particular, the path of order three in Theorem~\ref{theo1.4}
is necessary precisely when $G\in\mathcal F_3\cup\mathcal F_9$.

We outline the proof of Theorem~\ref{theo1.12}. A vertex of degree
one is a \emph{leaf}, and an edge incident with a leaf is a
\emph{pendant edge}. The two components
obtained by deleting a bridge from a connected graph are the
\emph{sides} of the bridge. The \emph{bridge tree} is obtained
by contracting each component left after deleting all bridges to
a vertex and retaining the bridges. It is a tree since a cycle in it
would give a cycle containing a bridge. The components corresponding
to its leaves are called \emph{end blocks}. Replacing each end block
of a cubic graph with bridges by a leaf leads to graphs with degrees
one and three in which we require all pendant edges to be cut.

We first treat connected graphs with degrees in $\{1,3\}$ and no
cycle of length four, allowing graphs with no leaves. Any two distinct vertices then have at most
one common neighbor. This limits the ways in which vertices outside
a configuration can be adjacent to vertices whose colors we change
simultaneously. In Section~2 we state the characterization for these
graphs in Theorem~\ref{theo2.2} and prove its sufficiency.
It is essential here to allow graphs without a perfect matching.
For example, one of the auxiliary graphs in Section~10 has two
leaves with a common neighbor.

In Sections~3--8 we prove necessity using the recoloring method
of Hao, Luo and M\'a\v{c}ajov\'a~\cite{HLM26} and the forks and strips
of pentagons introduced by Liu~\cite{Li26}. Liu~\cite{Li26} and
Frijio~\cite{Fr26} both use computer programs to check boundary
configurations on strips of pentagons. We derive the extension
rules by induction on the lengths of the two sides of a strip.
Our proof of Theorem~\ref{theo1.12} is entirely combinatorial.

In Section~9 we use Theorem~\ref{theo2.2} and reductions of
$4$-cycles to treat the bridgeless case and two related problems
for graphs with leaves. In Sections~10--12 we determine the
possible end blocks and the graphs that remain after replacing
them by leaves. Section~13 completes the proof of
Theorem~\ref{theo1.12}. In Section~14 we prove Theorem~\ref{theo1.4}
by recoloring two end blocks in each graph in
$\mathcal F_3\cup\mathcal F_9$ and deduce Corollary~\ref{coro1.13}.

\section{The two families of cubic graphs}

We first describe the graphs in Theorem~\ref{theo1.12}.
In both constructions we start with a connected graph in which each
vertex has degree one or three. Its leaves indicate where to attach
the end blocks. We call this initial graph a \emph{template}.
We describe the blocks to be attached before specifying the templates.

Let $L_0$ be obtained from $K_{3,3}$ by subdividing one edge with
a vertex $r$, called the \emph{root}. For each integer $h\geq0$,
let $a,b$ be the neighbors of $r$ in $L_h$. Delete the edges $ra,rb$,
add two new vertices $u,v$
and add the edges $ru,rv,uv,ua,vb$. The resulting graph, still
rooted at $r$, is $L_{h+1}$. We refer to this operation as adding
a \emph{layer}.

\begin{figure}[ht]
\begin{center}
\includegraphics[scale=0.95]{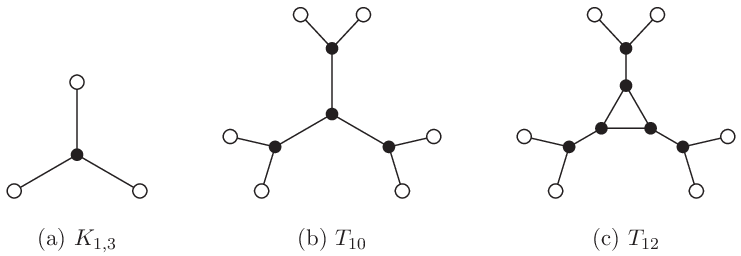}
\caption{The claw and the two templates on three cherries.
Each open circle is a leaf, to be replaced by one $L_h$. For $h=0$ throughout,
the orders are $22$, $46$ and $48$, respectively.}
\label{fig1}
\end{center}
\end{figure}

A \emph{cherry} is a copy of $P_3$ rooted at its middle vertex.
When a graph is said to contain a cherry, both leaves of the cherry
must be leaves of the graph. Three examples of templates are the
\emph{claw} $K_{1,3}$ and the graphs $T_{10}$ and $T_{12}$ shown
in Figure~\ref{fig1}. To obtain $T_{10}$ or $T_{12}$, join the roots
of three disjoint cherries to one new vertex or to distinct vertices
of a new triangle, respectively. The subscripts give the orders.

We next describe the remaining templates with three leaves. Take two disjoint
graphs, called \emph{poles}, each of which is either a vertex or a
triangle. Denote their vertices of attachment by $p_1,p_2,p_3$ and
$q_1,q_2,q_3$, respectively, where the three vertices are distinct
for a triangle and coincide for a single vertex. We call a pole
consisting of a single vertex a \emph{singleton} and the vertices
of a triangular pole its \emph{corners}.
For each $i\in[3]$, take a new vertex $z_i$ and attach a leaf to it.
Join $p_i$ and $q_i$ to $z_i$ as follows.

\begin{figure}[ht]
\begin{center}
\includegraphics[scale=0.95]{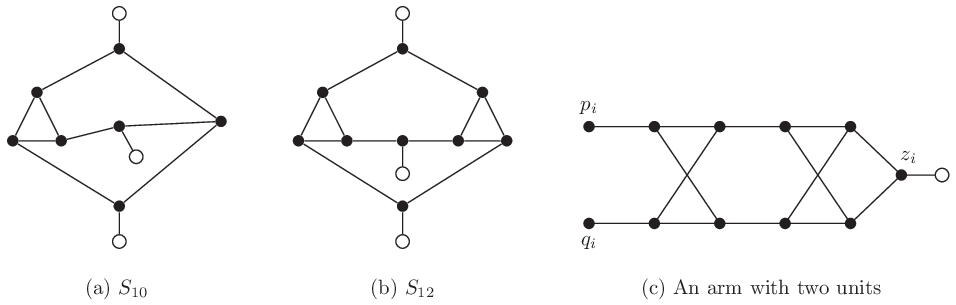}
\caption{Two-pole templates with (a) one and (b) two triangular poles.
Open circles denote leaves. In (c) the crossings are not vertices.}
\label{fig2}
\end{center}
\end{figure}

Choose a nonnegative integer $m_i$. If $m_i=0$, add $p_iz_i$ and
$q_iz_i$. Otherwise take $m_i$ disjoint copies of $K_{2,2}$,
called \emph{units}, in a fixed order. In each unit call the two
classes the \emph{left pair} and the \emph{right pair}. Join $p_i,q_i$
to the first left pair by a matching, join each right pair to the next
left pair by a matching and join the last right pair to $z_i$.
The part from the two poles to $z_i$ is the $i$th \emph{arm},
and $z_i$ is its \emph{hub}.
An arm with no unit is called \emph{empty}. Each pair of joining
edges is a \emph{junction}, including the two edges of an empty arm.
The \emph{initial} junction leaves the poles and the \emph{last}
enters the hub; they coincide on an empty arm. A corner of a
triangular pole on arm $i$ is said to have index $i$.
The two vertices in each pair may be ordered so that the matchings
preserve the order. Within each unit follow the edges joining
vertices in corresponding positions. This gives two paths, called the
\emph{tracks}, one from each pole to $z_i$. The choice of
junction matchings does not affect the isomorphism
type. At each unit the two vertices of either pair can be
interchanged independently within the unit, so we can align the
junctions in order from the poles outwards. We call the resulting graph a \emph{two-pole
template}. With all three arms empty and one or two triangular poles
we obtain $S_{10}$ or $S_{12}$, respectively (see Figure~\ref{fig2}).

\vspace{15pt}

A \emph{three-leaf template} is a claw or a two-pole template.
We use two types of rooted graphs with two leaves, called
\emph{allowed branches}. The first is a cherry. For the second,
take a two-pole template in which both poles are single vertices
and one arm has no unit. Delete the leaf on this arm and take its
former neighbor as the root. There is no restriction on the lengths
of the other two arms. To obtain a \emph{six-leaf template}, take
three disjoint allowed branches and join their roots either to a new
vertex or to the three distinct vertices of a new triangle. We call
this vertex or triangle the \emph{center} of the template.

\begin{figure}[ht]
\begin{center}
\includegraphics[scale=0.95]{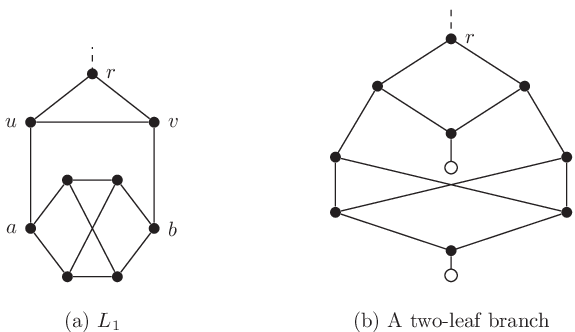}
\caption{The dashed edge leads towards the center. In (a) $u,v$ form the
added layer above $K_{3,3}-ab$. In (b) the two remaining arms have
zero and one unit. Open circles denote leaves.}
\label{fig3}
\end{center}
\end{figure}

Figure~\ref{fig3} shows $L_1$ and an example
of the second type of branch.

We can now define the two families. In a template, to \emph{replace}
a leaf by $L_h$ means to delete the leaf and join its former neighbor
to the root of a disjoint copy of $L_h$. The integer $h\geq0$ is
chosen independently for each leaf.
\begin{itemize}
\item[$($i$)$] $\mathcal F_3$ consists of the graphs obtained from a
three-leaf template by replacing each leaf by some $L_h$.
\item[$($ii$)$] $\mathcal F_9$ consists of the graphs obtained from a
six-leaf template by the same operation.
\end{itemize}
The three or six edges introduced by these replacements are bridges.
In the second family the three edges from the center to the branches
are also bridges. All remaining edges lie on cycles. Indeed, the
two tracks of any arm form a path between the poles. Return along
a different arm, using a triangle edge at either pole if needed.
The resulting cycle contains every junction edge of the first arm.
Unit and triangle edges lie on their own cycles. Finally, $L_0$
is bridgeless, and adding a layer replaces the path through $r$
by a longer path and adds an edge of a triangle, preserving
bridgelessness.

\begin{figure}[ht]
\begin{center}
\includegraphics[scale=0.95]{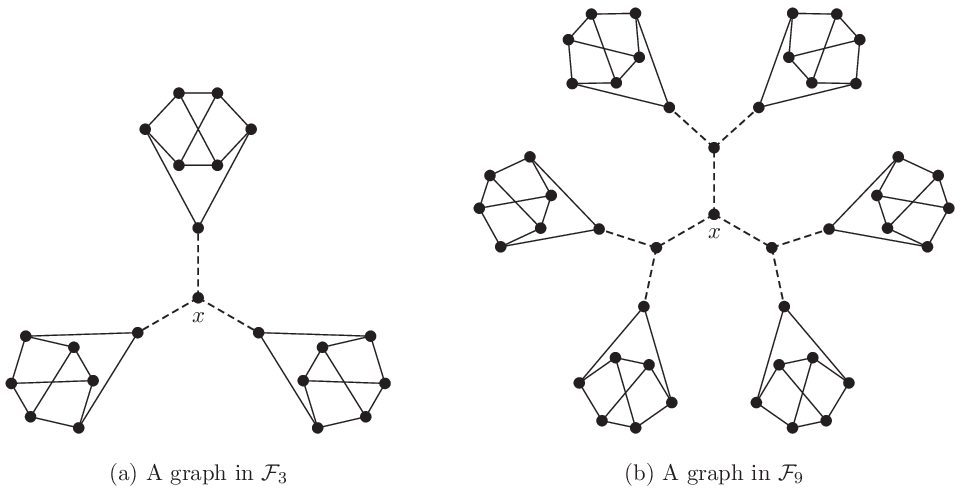}
\caption{The smallest members of the two families. The dashed edges
are the three bridges in (a) and the nine bridges in (b). Each copy
of $L_0$ is drawn with one crossing, which is not a vertex.}
\label{fig4}
\end{center}
\end{figure}

For example, take the templates in Figure~\ref{fig1}(a) and (b)
and replace every leaf by $L_0$. In the first graph a single
vertex is joined to three copies of $L_0$. In the second, each of
the three neighbors of the central vertex is joined to two copies
of $L_0$. The two graphs have orders $1+3\cdot7=22$ and
$1+3+6\cdot7=46$, respectively (see Figure~\ref{fig4}).
In (a) every bridge is incident with $x$. In (b) three bridges
are incident with $x$ and the other six join its neighbors to the
end blocks.

\vspace{15pt}

A \emph{signing} of a graph $G$ is a map $\sigma:V(G)\to\{+1,-1\}$.
We write $+$ and $-$ for the two signs and regard them as colors.
In sign assignments we abbreviate $\sigma(u)=\sigma(v)=s$
to $u=v=s$. When comparing two vertex labels, $u=v$ means that
they denote the same vertex.
The \emph{charge} of a finite vertex set is the sum of its signs. For a
finite graph put $Q(\sigma)=\sum_{v\in V(G)}\sigma(v)$, abbreviated
to $Q$ when the signing is clear. The signing is \emph{balanced} if
$Q=0$. Two vertices \emph{agree} if their signs are equal. We call
neighbors of a vertex \emph{like} or \emph{unlike} according as they
agree or disagree with it. An edge is an \emph{equality} if its ends
agree and is \emph{proper} otherwise. A signing is proper on a
subgraph if all its edges are proper.

A signing is \emph{admissible} if the equalities form a matching.
A vertex incident with no equality is \emph{free}; one incident
with exactly one equality is \emph{saturated}, and the other end
of that edge is its \emph{mate}. These terms refer to the graph
under consideration. A \emph{solution} is a balanced admissible
signing cutting every pendant edge. A graph is \emph{bad} if it
has no solution. Thus a cubic graph is bad if and only if it has
no $2$-bisection.

Figure~\ref{fig4}(a) shows the example of Esperet, Mazzuoccolo
and Tarsi~\cite{EMT17}, also discussed by
Frijio~\cite{Fr26}. To treat both graphs in
Figure~\ref{fig4}, write $L_0-r=K_{3,3}-uv$, where $uv$ is the
subdivided edge. In each part the two vertices of degree three
have the same neighbors, so in any admissible signing they both
oppose the majority sign of these neighbors. The two pairs have
opposite signs, since otherwise each vertex in a pair would have
two like neighbors. Hence $u$ and $v$ agree with their respective
pairs, and $L_0-r$ is balanced. In $L_0$ the charge equals the sign
of $r$, and $r$ is saturated, so its bridge must be cut.

Take the central vertex $x$ positive. In (a) the charge is
$1-3=-2$. In (b) each neighbor of $x$ of sign $s$ contributes
$s-2s=-s$ together with its two copies of $L_0$. At most one
neighbor is positive, so the charge is $4$ or $2$. Thus neither
graph admits a $2$-bisection.

\begin{obs}\label{obs2.1}
Let $\sigma$ be a signing of a graph $G$, and let $W\subseteq V(G)$
induce a properly signed subgraph. If all vertices of $W$ have
degree three in $G$, then
\begin{align}\label{eqn2}
 3\sum_{v\in W}\sigma(v)=\sum_{\substack{uv\in E(G)\\ u\in W,\ v\notin W}}\sigma(u).
\end{align}
\end{obs}

\pf
In the sum of the signed degrees over $W$, the contributions of
the ends of every edge of $G[W]$ cancel. Each remaining edge is
counted only at its end in $W$.
\qed

\bigskip

A \emph{square} is a cycle of length four, not necessarily induced.
A graph with no such cycle is \emph{square-free}.
The following result is the main step in our proof.

\begin{theo}\label{theo2.2}
Let $G$ be a connected simple graph with no square in which every
vertex has degree one or three. Then $G$ is bad if and only if it
is the Petersen graph or one of $K_{1,3}, S_{10},S_{12},T_{10},T_{12}$.
\end{theo}

We prove sufficiency by computing the charges of all templates,
including those with squares. In an admissible signing a triangle
has two corners of its \emph{majority sign} and one of its
\emph{minority sign}. At a singleton its sign is the majority
sign. In both cases the charge is the majority sign. At a pole,
an index $i$ is a majority or minority index according to the sign
of its attachment vertex on arm $i$.

A left or right pair in a unit is \emph{constant} if its signs
agree and \emph{nonconstant} otherwise. The \emph{first sign} of an arm
is the sign of its first left pair when constant, or of its hub
if the arm is empty. To \emph{continue properly} from a prescribed first sign means to
use that sign on all left pairs and the hub, its opposite on all
right pairs, and to cut the pendant edge if present. All junctions
after the initial one are then proper. We use the same convention
starting partway along an arm.

\begin{prop}\label{prop2.3}
In an admissible signing cutting all pendant edges, the possible
charges of a three-leaf template are $\pm2$, and those of a
six-leaf template are $\pm2,\pm4$. For any specified leaf there is a
signing of charge two in which this leaf is positive with a free
neighbor and at least one other leaf is positive.
\end{prop}

\pf
In the claw all leaves are free with the same sign, the center
is free and the charge is twice the leaf sign. Consider a
two-pole template. A constant pair forces the other pair
to be constant of the opposite sign. If both pairs are nonconstant,
every vertex in the unit has a like neighbor, so the next junction
must be proper on both tracks. This forces each subsequent left
pair, and hence its right pair, to be nonconstant. At the last junction
the hub cannot oppose two different signs. Thus all pairs are constant.

At each pole at least two first signs oppose its majority sign: a singleton
allows at most one equality and the majority corners of a triangle
are already matched to one another. Since any two subsets of
$[3]$ of size at least two intersect, the two pole majorities agree.
Each pole contributes its majority sign, the units contribute
zero and each hub cancels its leaf. Thus the charge is $\pm2$. To attain
charge two give both poles positive majority, placing triangle
minorities off the specified leaf's arm, at distinct indices if
both poles are triangles. Start all arms negatively
and continue properly. Outside the poles the only equalities are
at minority corners, on different arms. All leaves are positive,
and the specified hub is free.

In a six-leaf template each branch with root sign $t$ has charge
$-t$ and its root is free within the branch. This is clear for a
cherry. Otherwise restore the deleted leaf with sign $-t$.
The added edge is proper, so this preserves admissibility.
The two singleton poles agree by the preceding argument. The root
is the hub of an empty arm, so it is adjacent to both poles and
must oppose both. Hence each pole has sign $-t$ and the root is
free within the branch. The other hubs cancel their leaves and
the units are balanced, giving charge $t-2t=-t$. Conversely, take both poles of sign $-t$,
start the two remaining arms with sign $t$ and continue properly.

Let $s$ be the majority sign of the center. At most one root has
sign $s$, by the same saturation argument as at a pole. Hence
the total charge is $2s$ or $4s$. For $s=+$ use root signs
$-,-,+$ or $-,-,-$, respectively, in the order $+,+,-$ of the
corners for a triangular center. Put the branch containing the
specified leaf first. The only possible equality to a
branch is at a singleton or the minority corner, and the root
is free within that branch. In the first branch the joining edge is proper. Both leaves are
positive and their neighbors are free, since all edges within
this branch are proper. These neighbors coincide for a cherry. Reversing
all signs gives the negative charges.
\qed

\bigskip

\noindent\textit{Proof of the sufficiency in Theorem~\ref{theo2.2}.}
The Petersen graph has no isomorphic $3$-bisection~\cite{AGLM19}
and hence no $2$-bisection by~\eqref{eqn1}. In the claw and the two $T$
templates the only possible cycle is
the central triangle. In $S_{10},S_{12}$ a cycle not contained
in a pole must traverse at least two arms, using four edges, and
at least one edge of a triangular pole to change arms. Thus all
five graphs are square-free and are bad by Proposition~\ref{prop2.3}.
\qed

\section{Forks and linked stars}

For the necessity in Theorem~\ref{theo2.2}, suppose to the contrary
that $G$ is a connected simple square-free bad graph with all degrees one
or three, other than the Petersen graph and
$K_{1,3},S_{10},S_{12},T_{10},T_{12}$. We retain these assumptions
through Section~8. We shall first find two admissible signings of
opposite charges which differ only on a claw, and then study how
such claws can overlap. In these sections an \emph{arm} means a
neighbor of a specified center, rather than an arm of a template
in Section~2.

We first make the condition on pendant edges automatic. To obtain
$X$, at each leaf of $G$ add two disjoint infinite rooted binary
trees, joining the leaf to their roots. Each vertex of each tree has two
children. We call the added
vertices \emph{auxiliary vertices} and the vertices of $G$ the
\emph{original vertices}. The graph $X$ is connected, cubic and square-free.
In particular, two distinct vertices have at most one common
neighbor, since two common neighbors would give a square.
Fix a proper signing $\rho$ of the added trees, called the
\emph{reference signing}, such that the two roots adjacent to any
one original leaf have opposite signs. If $G$ is cubic, then $X=G$
and $\rho$ is the empty map. Thus $X$ is finite precisely in this
case.

A \emph{raw signing} of $X$ is a map $\sigma:V(X)\to\{+1,-1\}$
which agrees with $\rho$ at all but finitely many of the added
vertices. We extend the definition of \emph{charge} to $X$ and
define the \emph{cost} as follows:
\begin{align*}
 Q(\sigma)&=\sum_{v\in V(G)}\sigma(v)+
   \sum_{v\in V(X)\setminus V(G)}(\sigma(v)-\rho(v)),\\
 c(\sigma)&=|\{vw\in E(X):\sigma(v)=\sigma(w)\}|.
\end{align*}
Both quantities are finite, since $\rho$ is proper and $\sigma$
differs from it at only finitely many auxiliary vertices. For a finite
set $U\subseteq V(X)$, we call $X[U]$ the \emph{body}, $X-U$ its
\emph{exterior} and the edges leaving $U$ the \emph{seams}. We often
identify a body with its vertex set. By a signing of the exterior
we mean the restriction of a raw signing $\sigma$. Its charge is
$Q(\sigma)-\sum_{v\in U}\sigma(v)$, which is independent of the signs
on $U$, and its cost is the number of equalities with both ends
outside $U$. We call an exterior signing
\emph{balanced} if its charge is zero. Admissibility, freeness and
saturation in the exterior are tested without the seams. When we
need to stress that a vertex is free or saturated in $X$ itself,
we say \emph{physically free} or \emph{physically saturated}.
In an admissible signing the mate relation is mutual; we call
an edge joining mates a \emph{match}.

An admissible raw signing is called a \emph{sink}. In any sink
all vertices of the added trees have their reference signs. Indeed,
otherwise a vertex farthest from the root of its tree among those
whose signs differ from $\rho$ would agree with both its children.
Consequently each original leaf agrees with exactly one of its two
new neighbors, and the original pendant edge is proper. Conversely,
any admissible signing of $G$ cutting all its pendant edges extends
to a sink by using $\rho$ on the added trees. Thus there are only
finitely many sinks, and none has charge zero. Reversing all signs
and interchanging the two trees at each leaf by a fixed rooted
isomorphism gives an involution on raw signings. Indeed, the two
trees have opposite reference signs at corresponding vertices,
so this operation preserves the cost and negates the charge.
For $X=G$ this is just reversal
of all signs. We use this symmetry to \emph{normalize} a specified
sign to $+$, transporting the vertex labels with the involution.

To \emph{flip} a finite set of vertices is to reverse all their
signs. The change in charge is $-2$ times the sum of their old
signs, and only edges leaving the set change their contribution to
the cost. In particular, flipping a vertex which agrees with $k$
neighbors changes the cost by $3-2k$. If $k\ge2$, we call the vertex
\emph{eligible} and the flip a \emph{descent}. Since a descent
strictly decreases the cost, every maximal sequence of descents
ends at a sink. A \emph{descendant} of a raw signing is a signing
obtained from it by zero or more descents.

Call a raw signing \emph{mixed}
if two sequences of descents starting from it end at sinks whose
charges have opposite signs. We use the following form of Liu's
observation~\cite{Li26}.

\begin{obs}\label{obs3.1}
Every sequence of single vertex flips joining two sinks of opposite
charge signs contains a mixed signing.
\end{obs}

\pf
Label each nonmixed signing by the common charge sign of its
descendant sinks. Across a single flip, exactly one direction is
a descent, so two labeled signings must have the same label if
they are a single flip apart. The result follows.
\qed

\bigskip

Starting with any raw signing, descend to a sink. Its image under
the involution has opposite charge, and the two agree off $G$.
They are therefore joined by finitely many single flips. By
Observation~\ref{obs3.1} a mixed signing exists; let $m$ be the
minimum cost of one. In particular, no sequence of single vertex flips of cost
strictly less than $m$ throughout joins two sinks of opposite charge
signs.

We also use the charge estimate of Hao, Luo and M\'a\v{c}ajov\'a~\cite{HLM26}.
We include the argument since $X$ need not be finite.
For a raw signing $\sigma$, let $r_+(\sigma)$ be the minimum number of
positive edges whose deletion leaves a matching of positive edges,
where an edge is positive if both ends are positive. Define
$r_-(\sigma)$ similarly.

\begin{lem}\label{lem3.2}
If $\tau$ is a sink reached from $\sigma$
by descents, then
\begin{align*}
 Q(\sigma)-2r_+(\sigma)\le Q(\tau)\le Q(\sigma)+2r_-(\sigma).
\end{align*}
\end{lem}

\pf
Mark $r_-(\sigma)$ negative edges so that the unmarked negative
edges form a matching. Mark every new negative edge as it arises,
erasing marks when edges cease to be negative. The unmarked
negative edges still form a matching. A descent at a positive vertex creates
at most one mark, whereas one at a negative vertex destroys at least one:
of its two or more incident negative edges at most one is unmarked.
Thus there are at most $r_-(\sigma)$ more negative descents
than positive ones. Since each negative descent adds two
to the charge and each positive one subtracts two, this gives the
upper bound. Marking positive edges instead bounds the excess of
positive over negative descents by $r_+(\sigma)$, giving the lower
bound without changing the reference signing.
\qed

\bigskip

Every raw signing has even charge: $G$ has even order by the degree
sum formula and the auxiliary contributions are even. In particular,
if all eligible vertices of a mixed signing are positive, its charge
is at least two. Indeed $r_-=0$ and we can descend to a sink of positive
charge. Similarly, if all are negative its charge is at most $-2$.

A \emph{fork} consists of an induced claw $(C;A,B,J)$ with center
$C$ and leaves $A,B,J$, called its \emph{arms}, and an admissible
signing of its exterior $E$ of charge zero and cost $m-5$.
We require the two exterior neighbors of each arm to have opposite
signs and all six such vertices, called \emph{pins}, to be distinct
and free in $E$. The two pins at an arm form a \emph{row} and are
called \emph{siblings}. We call the other vertices of $E$ \emph{nonpins}.
For each $s\in\{+1,-1\}$, give all three
arms sign $s$ and $C$ sign $-s$. Each arm agrees with exactly one
of its pins, so the resulting signing is a sink of charge $2s$ and
cost $(m-5)+3=m-2$. We call these two extensions the \emph{native phases}
of the fork. The entire claw lies in $G$, since its four signs
change between the phases whereas all sinks agree on auxiliary
vertices. By Observation~\ref{obs3.1}, no sequence of single vertex
flips joins the phases at cost less than $m$ throughout.

\begin{lem}\label{lem3.3}
There exists a fork.
\end{lem}

\pf
Let $\sigma$ be a mixed signing of cost $m$. Flipping an eligible
vertex gives a signing of cost less than $m$, and hence determines
the sign of the charge of every sink subsequently reached by descents.
Partition the eligible vertices into two sets according to this sign.
Both sets are nonempty since $\sigma$ is mixed. Call two eligible
vertices \emph{opposed} if they belong to different sets. Flipping one
or the other cannot lead to a common descendant:
descending from it to a sink would give both charge signs.

Nonadjacent eligible vertices can be flipped in either order, as
can adjacent ones of opposite signs or with three like neighbors
each. If adjacent like vertices have three and two like neighbors,
respectively, flip the second, the first and the second again. Each
flip is a descent with two like neighbors, and the result is the
same as flipping the first alone. In all these cases the two
first moves have a common descendant. Thus opposed vertices are adjacent,
have the same sign and have exactly two like neighbors each.

Every eligible vertex is opposed to every vertex of the other set.
Hence all have the same sign, say positive, and each set has size at
most two. Since two sets of size two would give a square, there
are just two or three eligible vertices. Reverse any opposed pair
together. Each has one like and one unlike neighbor outside the
pair, so the cost stays $m$ and both vertices remain eligible.
Their individual flips now give the same two successors in reverse
order. The new signing is mixed and still has minimum mixed cost,
so the preceding argument applies again. Since the reversed pair
is now negative, all eligible vertices are negative. Applying
the observation after Lemma~\ref{lem3.2} to both signings gives
\begin{align*}
 Q(\sigma)\ge2,\qquad Q(\sigma)-4\le-2,
\end{align*}
so $Q(\sigma)=2$.

For any eligible vertex adjacent to all the other eligible vertices,
its unique negative neighbor must have a mate: otherwise flipping
the vertex leaves no eligible vertex and gives a balanced sink.
Indeed, all other eligible vertices lose a like neighbor, and only
the negative neighbor gains one.
The negative neighbors of an opposed pair cannot both have
mates. Reversing the pair would then give two further eligible
vertices if these neighbors differ, or a vertex with three like
neighbors if they coincide. Both possibilities violate the
properties of minimum-cost mixed signings proved above.
Thus the eligible vertices cannot be pairwise adjacent. Since
the two opposed sets are completely joined, there are three
eligible vertices inducing a path $a,b,c$, with
$b$ opposed to both $a,c$.

It follows that the negative neighbor $z$ of $b$ has a mate $z'$,
while the negative neighbors $a',c'$ of $a,c$ are free. Hence
$z$ meets neither $a$ nor $c$. Reverse $a,b$. The three eligible
vertices are now $a,b,z$, in path order, since $a,b$ remain
eligible and $z$ agrees with $b,z'$. Applying the same argument
with signs reversed to the endpoint $z$, we see that its neighbor
$d$ other than $b,z'$ is positive and free. It was free originally
as well. Indeed $d$ is neither $a$ nor $c$, so cannot meet $b$,
and $da$ would give the square $d a b z d$.

Delete the claw $(b;a,c,z)$. Let $x,y$ be the positive neighbors
of $a,c$ other than $b$. Neither was eligible, so $x,y,z'$ become
free. The other pins $a',c',d$ were already free. Each row has
opposite signs, and any repeated pin would give a square through
$b$. We have removed charge two and exactly five equalities
$ab,bc,ax,cy,zz'$, leaving the required exterior.
\qed

\bigskip

The \emph{activity} of a pin is the number of its saturated
neighbors in the exterior. A pin is \emph{active} if this number
is positive and \emph{passive} otherwise. A \emph{proper path} uses only
proper edges. We sometimes put signs in superscripts, as in $p^+$
and $q^-$.

\begin{lem}\label{lem3.4}
Let $E$ be the exterior of a fork. Then the following hold in $E$.
\begin{itemize}
\item[(1)] There is no proper path $ptv$ such that $p$ is a pin and
both $t$ and $v$ are saturated.
\item[(2)] Adjacent pins in different rows cannot both be active.
\item[(3)] The ends of a proper path on three saturated vertices are
mates. A proper path avoiding the pins cannot have successive
statuses saturated, saturated, free, saturated, saturated with
no two vertices mated.
\end{itemize}
\end{lem}

\pf
We use the same detour between the two native phases in all cases.
Suppose a forbidden path exists. In (1) normalize $p$ to be positive
and let $A$ be its arm. In (2) write $p^+,q^-$ for the adjacent
active pins at $A,B$, respectively, and choose saturated neighbors
$t^-,w^+$ of $p,q$, respectively. Use the following ordered path $P$:
\begin{align*}
 (1)\quad p,t,v;\qquad
 (2)\quad t,p,q,w;\qquad
 (3)\quad\text{the given path in either order}.
\end{align*}
In (3) the path avoids pins, by saturation for the three-vertex
path and by hypothesis for the longer path. No two vertices of $P$ are
mates in either phase. In (1) and (2) pins can be matched only to arms, and the
two saturated nonpins have opposite signs. In (3) this follows
from the assumed violation, since consecutive edges are proper.

Starting with positive arms, flip one vertex at a time in order:
\begin{align*}
                 P,\quad B,C,J,A,\quad P .
\end{align*}
This leaves only the claw reversed. To bound the cost of the two
path portions, start from either native phase and traverse the
sequence towards the middle, thus using $P$ in reverse order from
the negative-arm phase. The first two path vertices are saturated
and at most one later vertex is free. Indeed, in (1) only $p$
can be free, in the negative-arm phase, and in (2) the positive-arm
phase matches $p$ while the negative-arm phase matches $q$.

A nonempty prefix with $a$ saturated and $b$ free vertices loses $a$ matches.
The proper degrees sum to $2a+3b$, and each of the $a+b-1$
path edges in the prefix is counted twice. Thus at most $2+b$
proper edges leave it. The cost increases by at most $2+b-a\le1$:
if $b=1$, the prefix already contains the first two saturated
vertices, and otherwise $a\ge1$.
Thus both path portions have cost at most $m-1$.

After the first $P$ the cost is at most $m-3$ except in (2),
where it is at most $m-2$, by the same bound for the whole path.
Indeed $(a,b)$ is $(3,0)$ in (1), $(3,1)$ in (2), and
$(3,0)$ or $(4,1)$ in (3).
Flipping $B$ costs one in the former cases and saves one in (2),
where both its pins are now positive. Thus the cost is at most
$m-2$ just before flipping $C$. The flips of $C,J$ cost one and
save one, respectively: $C$ agrees only with $B$, then $J$ agrees
with $C$ and one pin. The last arm $A$ agrees at least with $C$,
so its flip costs at most one. The entire sequence stays below $m$,
a contradiction.
\qed

\bigskip

We introduce some terminology for simultaneous changes of signs.
A vertex that acquires a new equality is called a \emph{recipient}
and is said to \emph{receive} that equality. For a change from an admissible
signing to remain admissible, it
is necessary and sufficient that each recipient be free or lose its
old mate in the same change, and that no vertex receive two
equalities. A pin receiving an equality in the exterior
must have a proper seam; such a seam \emph{protects} the pin.
At an internal vertex of a path, the neighbor other than its predecessor
and successor is called its \emph{spare}. At an endpoint of degree two
in the exterior, its spare is its other exterior neighbor. If $t$ is a saturated
neighbor of a pin $p$, the neighbor of $t$ other than $p$ and its
mate is free by Lemma~\ref{lem3.4}(1). We call this neighbor the
\emph{far tip} of $t$ with respect to $p$.

We will use the following \emph{elementary repair} repeatedly.
Let $p$ be a pin of sign $s$ at $A$. If its
two exterior neighbors are mates, flip $p$ and one of them, $t$. The omitted
neighbor loses $t$ and receives $p$, while $t$ receives its far tip.
The same flip works if $t$ is the only saturated neighbor and the
free spare is a nonpin or the sibling of $p$. In this case the spare receives
$p$ and $t$ exchanges its
mate for its far tip. In either case put $C=A=s$, $B=J=-s$.
The other neighbor of $p$ and the far tip of $t$ have signs
$-s$ and $s$, respectively, so are distinct. Both pins at $A$ now
have sign $-s$. If the far tip is a pin, it is in a different row.
The only equality inside the claw is $CA$.
All receiving pins are protected, and the charge is zero.
Indeed $p$ and $t$ had opposite signs, and the four vertices of
the claw now have sum zero. Thus neither configuration can occur.

For a vertex $C$ we refer to the configuration consisting of $C$
and its three neighbors as the \emph{star at $C$}; deleting the star
means deleting all four vertices. In a sink, a \emph{good center} of sign $s$
is a free vertex
of sign $s$ whose three neighbors, called its arms, are saturated
and each have a free neighbor other than the center. This last
neighbor, necessarily of sign $s$, is the \emph{tip} of the arm. Good centers
of the same sign are \emph{linked} if they share an arm or have
two arms which are mates, one at each center. A fork center is good
in either native phase. No auxiliary vertex is good, since its
children are free, and no original leaf is good, since it is
saturated. Thus good centers have degree three in $G$ and all
their arms belong to $G$.

\begin{lem}\label{lem3.5}
In a sink of charge $-2s$, two arms of a good center of sign $s$
cannot be mates. If the cost is $m-2$, deleting this star gives
a fork.
\end{lem}

\pf
If two arms are mates, flip the center, one of the pair and the
third arm. Their old sum is $-s$. The omitted arm acquires the
center instead of its mate, and the two flipped arms receive distinct
free tips by the square condition. This gives a balanced sink, a
contradiction. Thus every mate
lies outside the star and the star is induced. Its deletion removes
charge $-2s$ and exactly three equalities. The mates become free,
the tips were free and a repeated pin would give a square.
\qed

\bigskip

For the next two lemmas we allow bodies larger than a claw.
In an admissibly signed exterior $H$ we call a specified free
vertex incident with a seam a \emph{contact}.
A vertex of $H$ that is not a contact is a \emph{noncontact}.
Activity and passivity are defined as for pins, using only edges
of $H$. Given one neighbor of a contact in $H$, its \emph{spare}
is its other neighbor there, if present.
If a proper path reaches a saturated vertex of degree three in $H$,
we call its other proper neighbor the \emph{far tip} when that
neighbor is free. A \emph{rephasing} is a finite change in the exterior preserving
admissibility, charge, cost and the signs and freeness of all
contacts.

The following lemma gives a common path argument for the forks,
the larger configurations in Section~4, the strips in Section~7
and the final step in Section~8.

\begin{lem}\label{lem3.6}
Let $H$ be an admissibly signed exterior. Its contacts have degree
one or two and are partitioned into rows, each consisting of one
contact or two contacts of opposite signs, called siblings. All
other vertices have degree three. Every component meets a contact
and no edge joins different rows. Suppose that under every
rephasing all contacts are passive and the ends of every proper
path on three saturated vertices are mates. After a possible
rephasing, one of the following holds.
\begin{itemize}
\item[(a)] $H$ is properly signed and no path joins different rows.
\item[(b)] We can flip a finite set of old sign sum $b$ in $H$,
preserving admissibility there. Among the contacts only those
flipped and their siblings can receive equalities. The possible
changes are
\begin{align*}
\begin{array}{c|c}
 \text{contacts flipped (old signs)} & b\\ \hline
 \text{none} & \pm1\\
 \text{one }(s) & 0\ \text{or }s\\
 \text{two on different rows }(s,t) & (s+t)/2 .
\end{array}
\end{align*}
A flipped contact of degree one in $H$ stays free there.
\item[(c)] A free noncontact $u$ of sign $-s$ has $i\ge1$ contact
neighbors; its remaining neighbors are saturated with free
noncontact far tips. For $i=1$ the two saturated neighbors are
not mates.
\end{itemize}
If $H$ contains a match, we can choose the rephasing and the
outcome so that $i\le2$ in (c) and the following additional
property holds. If two contacts $p,h$ are flipped
in (b) or occur at $u$ in (c), they have the same sign $s$.
At either one we may instead make a one-contact change as in (b)
with $b=0$ or $s$, allowing the other as one extra recipient.
\end{lem}

\pf
Write $\sigma$ for the current signing, also after rephasing.
We shall flip shortest paths with alternating signs. A free vertex
off such a path has at most one neighbor on it. Indeed, two such
neighbors would have the same sign and hence even distance along
the path. Distance two gives a square and a larger distance gives
a shortcut. Thus no free vertex off the path receives two equalities.

First suppose $H$ is proper and (a) fails. Take a shortest path
between different rows, with ends $p,q$ of signs $s,t$. Its length
$d$ is at least two, and it has no internal contact. Suppose a
contact $h$ off the path meets an internal vertex. We may assume
$h$ is on a different row from $p$. By minimality the vertex it
meets must be the predecessor of $q$. Thus $h$ has the sign of
$q$, so is on a different row from $q$ too. As $h,q$ are at
distance two, $d=2$, giving (c) with $i=3$. Otherwise flip the
path. Each vertex has at most one neighbor off the path, and the
only other contacts that can receive equalities are siblings at
the ends. Thus we obtain (b) with sum $(s+t)/2$.

Now suppose $H$ contains a match. Over all rephasings minimize
the distance $d$ from a contact to a saturated vertex. Such a
distance exists since each component meets a contact. Take a
shortest path
\begin{align*}
 p=v_0,v_1,\ldots,v_{d-1}=u,v_d=t,\qquad \sigma(p)=s.
\end{align*}
By passivity $d\ge2$. All vertices before $t$ are free and
only $p$ is a contact. Minimality leaves just two possible
complications along the interior of the path: only $v_1$ can
meet another contact, and only $u$ can meet a saturated vertex.
Indeed any other such incidence would shorten the distance from
a contact to a saturated vertex.

Each saturated neighbor $t'$ of $u$ has a free noncontact far
tip. Otherwise its other proper neighbor $v$ is a noncontact
by passivity and must be saturated. Let $r$ be the other proper
neighbor of $v$. If $r$ is saturated, the path $t',v,r$ forces
$r$ to be mated to $t'$. Flip $t',v$. They lose their two old
matches and receive $u,r$, respectively. Thus $r$ is either free
before the flip or loses $t'$ in the flip. The vertices $u,r$
have opposite signs and hence are distinct. Since all contacts are passive, neither $t'$ nor
$v$ has a contact neighbor. Thus the contacts keep their signs
and remain free. The two flipped signs cancel and the number of
matches is unchanged. This rephasing makes $u$ saturated at
distance at most $d-1$ from $p$, a contradiction.

If $u$ has two saturated neighbors which are not mates, $d=2$
gives (c) with $i=1$. For $d\ge3$ flip them and $u$, of sum
$-\sigma(u)$. The outside recipients are the free noncontact
predecessor of $u$ and the two free noncontact far tips, distinct
by square-freeness and opposite in sign to the predecessor.
This gives the first line of (b).

Otherwise flip the whole path. Its sum is zero for odd $d$ and
$s$ for even $d$. Each vertex has at most one proper neighbor
outside the path, since $p$ has degree at most two, the internal
vertices use two path edges and $t$ loses its mate. The far tip
at $t$ is free. By minimality of $d$, all outside recipients
are free except possibly a second saturated neighbor of $u$.
Such a neighbor must be mated to $t$ by the preceding case.
It loses $t$ when it receives $u$ and cannot meet an earlier
vertex by minimality. No free recipient is hit twice.
Thus we have the middle line of (b) unless another contact $h$
meets $v_1$, since contacts adjacent to $p$ must be its siblings.

In this last case $h$ has sign $s$ and is on a different row.
The same path flip works with $h$ as one additional recipient,
and exchanging $p,h$ gives the other choice in the last assertion.
For $d=2$ we have (c) with $i=2$. For $d\ge3$ instead flip
$p,v_1,h$, of sum $s$. The recipients are the free noncontact
$v_2$ of sign $s$ and the spares of $p,h$ when present. These
spares have sign $-s$, are free by passivity and distinct by
square-freeness. Any spare that is a contact is a sibling. This
gives the last line of (b). In all our flips a contact of degree
one is flipped with its neighbor and therefore stays free.
\qed

\begin{lem}\label{lem3.7}
Let $\sigma$ be a sink and let $U\subseteq V(G)$ be a body in $X$.
Suppose that every seam at $U$ is incident with a vertex of degree
one in $X[U]$, called a \emph{body leaf}. The two outside neighbors
of each body leaf form a row of contacts. Suppose that all contacts
are distinct, the signs on each row are opposite, the exterior is
properly signed and no path in the exterior joins different rows.
If a negative body leaf of degree three in $G$ has a physically free
positive neighbor in $U$, then there is a sink of charge $Q(\sigma)+2$.
\end{lem}

\pf
Let $L$ be the negative body leaf in the hypothesis and $y$ its
free positive neighbor in $U$. Its two contacts lie in $G$ since
$d_G(L)=3$. Every component of $X-U$ meeting $G$ lies entirely
in $G$: otherwise an original leaf outside $U$ would agree with
one of its two added roots in the properly signed exterior.
In particular these components are finite and every vertex in
them has degree three in $G$.

The two contacts of $L$ belong to one such component $W$. Indeed,
no exterior path joins different rows, so otherwise each component
at $L$ would have only one edge to $U$. Applying~\eqref{eqn2}
to that component would make an integer multiple of three equal
to $\pm1$. Thus $W$ is a finite connected square-free bipartite
graph in which just two vertices, the contacts $p,n$, have degree
two and all others have degree three.

We claim that every such graph $W$ admits an admissible signing
of one of the following types:
\begin{itemize}
\item[(A)] charge zero, with $p,n$ of the same sign;
\item[(B)] charge two, with $p,n$ both positive or of opposite
signs with the negative one free.
\end{itemize}
In (A) we can choose either common sign by reversal.
Take a proper signing $\eta$ of $W$. As in
Observation~\ref{obs2.1}, cancellation along the edges of $W[R]$
gives, for every $R\subseteq V(W)$,
\begin{align*}
 3\sum_{v\in R}\eta(v)
    =\sum_{v\in R}(3-d_{W[R]}(v))\eta(v).
\end{align*}
For $R=V(W)$ the right side is $\eta(p)+\eta(n)$, necessarily zero.
Take $p$ positive and $n$ negative. For a component of $W-\{p,n\}$
the right side is the number of edges from it to $n$ minus the
number to $p$. Its absolute value is at most two, so it too is zero.
Thus each component is balanced and meets $p,n$ equally often.

First let $p,n$ be nonadjacent. If $W-\{p,n\}$ is disconnected,
there are two components, each meeting $p,n$ once. Flip $n$ and
one component. The two new equalities are disjoint, one to each
component, and the charge rises by two with both $p,n$ positive.
This gives (B).

Otherwise the two neighbors of $p$ are connected in $W-\{p,n\}$,
so there is a cycle through $p$ avoiding $n$. Take a shortest such
cycle $Z$. Since $p$ has degree two, both its neighbors lie on $Z$.
If a vertex outside $Z$ other than $n$ had two neighbors on $Z$,
the arc between them avoiding $p$ would have even length by
bipartiteness and length at least four by square-freeness.
Replacing that arc by the two-edge path through the outside
vertex would give a shorter cycle through $p$ avoiding $n$.
Every vertex on $Z$ has at most one neighbor outside.
Thus if $n$ has at most one neighbor on $Z$,
flipping $Z$ creates a matching and gives (A), since $Z$ is
balanced. If both neighbors of $n$ lie on $Z$, flip $Z$ and $n$.
Again the edges leaving the flipped set form a matching. Now $p$
is negative and free, $n$ is positive and the charge is two,
giving (B).

Finally let $p,n$ be adjacent, with respective other neighbors
$u,v$. These are distinct by bipartiteness and nonadjacent by
square-freeness. The component count above shows that $W-\{p,n\}$
is connected; only $u,v$ have degree two there. Apply the
nonadjacent case just proved to this smaller graph with terminals
$u,v$. Give $p,n$ the signs opposite to $u,v$, respectively,
so the restored edges $pu,nv$ are proper. In (A) choose $u,v$
negative, giving (B) on $W$. In (B), if both are positive we obtain
(A). In both cases the only new match is $pn$. If $u,v$ have
opposite signs, then $p,n$ are free and the charge stays two,
giving (B). This proves the claim.

The proper signing of $W$ has charge zero by the degree count,
so originally the sum on $V(W)\cup\{L\}$ is $-1$. In (A) choose
both contacts negative and give $L$ sign $+$. The only equality
at $L$ is $Ly$, which is allowed since $y$ was free. In (B)
keep $L$ negative. At most one contact is negative and if so it
is free in $W$. In either case the new sum is $1$ and the signing
of $X$ is still admissible, as required.
\qed

\begin{lem}\label{lem3.8}
There is a sink of charge $-2$ and cost $m-2$ with two linked
good positive centers.
\end{lem}

\pf
Start with a fork by Lemma~\ref{lem3.3}. We seek a second good
center of the same sign as $C$, linked to it in a native phase.
Normalizing this sign to $+$ will give the desired sink. If a pin $p$ of sign $s$
at $A$ has two saturated neighbors, use the phase $C=s$. Now $p$
is free, $A$ is saturated with free tip $C$, and the other two
neighbors have free far tips. Even if pins, those tips stay free
since their sign is $s$ and the arms have sign $-s$.
Thus $p$ is good and shares $A$ with $C$. With just one saturated
neighbor the elementary repair forces the spare to be a pin of
another row. This spare is passive by Lemma~\ref{lem3.4}(2);
in the same phase it is matched to its arm and has a free further
proper neighbor, again of sign $s$. This also makes $p$ good. Thus in any
fork an active pin of sign $s$ is a good center sharing its arm with $C$
in the phase $C=s$.

As every rephasing of the exterior still gives a fork,
we can now assume that all pins are passive under every rephasing.
Suppose pins $p,q$
of different rows $A,B$ are adjacent. Flip them both and give
$A,B$ the respective old signs of $p,q$. These signs are opposite.
The spares of $p,q$ are free and distinct, and both seams
at each of $A,B$ are proper. Unless both spares belong to row $J$,
put $J$ opposite its receiving pin, if any, and $C=-J$.
The two flips cancel in charge, as do $A,B$ and $C,J$.
Only $J$ has a matching seam, and $C$ agrees with just one
of $A,B$, giving a balanced sink. Thus at every cross-row
edge both spares belong to the third row. Starting with any such
edge and continuing through its endpoints now gives a cycle of pins:
the row labels repeat with period three and the signs alternate.
Its length is therefore six, using all pins. The cycle, claw and
seams exhaust the cubic connected graph $X$, with the three arms
joined to opposite pairs of cycle vertices. This is the Petersen
graph: for example, label $C$ by $45$, the arms by $12,13,23$
and the cycle, starting at a pin of the first arm and proceeding
towards a pin of the second, by $34,25,14,35,24,15$. Here $ij$
denotes $\{i,j\}$ and adjacency is disjointness. But either $X$
is infinite or $X=G$ is not the Petersen graph.

We may therefore apply Lemma~\ref{lem3.6} with the pins as contacts:
no edge joins different rows, every exterior component meets a pin
by connectivity,
and Lemma~\ref{lem3.4}(3) supplies the saturated-path condition.

In (a), take $C$ positive and all arms negative. The claw lies in
$G$ since $C$ is good. Some arm has degree three in $G$: otherwise
all three arms would be leaves of the connected graph $G$, giving
$G=K_{1,3}$. Lemma~\ref{lem3.7} raises the charge from $-2$
to zero.

In (b) the new exterior charge is $-2b$. For $b=\pm1$ all flipped
pins, if any, had sign $b$; take arms $b$ and center $-b$. For
$b=0$, choose a flipped pin of old sign $s$ at $A$ and put
$C=A=s$, $B=J=-s$. Any second flipped pin had sign $-s$ on
another row. Thus in both cases the claw contributes $2b$ and
each changed row has two proper seams. Every unchanged row
contributes one match, and the only possible internal equality
is $CA$ in the zero case. This gives a balanced sink.

In (c) take arms $s$. Each pin adjacent to $u$ is now matched
to its arm, and its spare stays free by passivity: if a pin, it
has sign $-s$. The saturated neighbors of $u$ keep their free
nonpin tips. Thus $u$ is good of sign $-s$, linked to $C$ through
a pin-arm match. Normalizing the signs proves the lemma.
\qed

\bigskip

Call a sink of charge $-2$ and cost $m-2$ \emph{qualifying}.
For each qualifying sink, form the graph whose vertices are the
good positive centers, two centers being adjacent if they are linked.
Choose a qualifying sink and a component $K$ of this graph so that
$x=|K|$ is as large as possible. This is possible since there are
only finitely many sinks, and $x\ge2$ by Lemma~\ref{lem3.8}. We
identify $K$ with its vertex set and put
\begin{align*}
 U=K\cup\bigcup_{C\in K}N_X(C),\qquad F=X-U.
\end{align*}
For $C\in K$, let $E_C$ be the exterior of the star at $C$.
We call $C$ an \emph{owner} of each of its arms. Each arm is
negative and has a mate, so it has just one or two owners in $K$.
We call it \emph{private} in the first case and \emph{shared}
in the second. Vertices of $F$ adjacent to $U$
are called \emph{ports}; all others in $F$ are \emph{nonports}. A port is
\emph{single} if it has one
seam and \emph{repeated} if it has more than one. An arm has its mate among the arms
or at a negative port; each proper neighbor is a center or a free
positive port. Consequently each negative port has just one seam,
its match, and positive ports are physically free. All ports are
free in $F$.

\begin{lem}\label{lem3.9}
Every rephasing of $F$ with the ports as contacts, keeping $U$
fixed, leaves a qualifying sink in which $K$ is still a full
component of linked good positive centers.
\end{lem}

\pf
The seams and interior equalities are unchanged. Positive tips
stay free and negative ports keep their matching seams, preserving
admissibility, charge, cost and all centers and links of $K$.
Any new center joining the component contradicts maximality.
\qed

\section{Positive ports and small configurations}

At a positive port $p$ meeting an arm of $C\in K$, consider
the fork with exterior $E_C$ from Lemma~\ref{lem3.5}. Its positive
pin $p$ is passive there: otherwise the opening argument of
Lemma~\ref{lem3.8} makes $p$ a good positive center linked to
$C$, contradicting $p\notin K$. Thus $p$ is also passive in $F$,
whose matches survive in $E_C$.

We use the four templates $T_{10},T_{12},S_{10},S_{12}$ of
Section~2. Call their three cherry roots or hubs the \emph{outer
vertices}. Each is joined to each pole, a singleton or a triangle,
with the three joins to a triangle at distinct corners. A $T$
body has one pole and an $S$ body two. A \emph{branch} consists
of an outer vertex and its remaining neighbors, the \emph{body
leaves}. They need not be leaves of $G$.

\begin{lem}\label{lem4.1}
Let $O_1,O_2$ be distinct centers in $K$ and $O_3$ a negative
vertex of $F$. They cannot have the following configuration.
There are $d\in\{1,2\}$ pairwise disjoint poles avoiding the
$O_i$, each of one of the following forms:
\begin{itemize}
\item a common neighbor of the three $O_i$;
\item a triangle whose corners at $O_1,O_2$ are mated and whose
corner at $O_3$ is positive.
\end{itemize}
The remaining arms of $O_1,O_2$ are all distinct, no two are
mates, and their positive tips are distinct. The remaining
neighbors of $O_3$ are positive saturated vertices, no two
mated, each with a physically free neighbor other than $O_3$.
\end{lem}

\pf
A singleton pole is a negative arm mated to $O_3$, so there
is at most one. Each triangular pole has signs $-,-,+$, with
the positive corner free. Thus we obtain one of the four bodies
above. It is induced: the only possible extra edges are between
body leaves, and a positive saturated leaf cannot be the positive
tip of an arm. Edges between leaves of the same sign are excluded
by hypothesis.

Delete the body, writing $H$ for its exterior. Each body leaf
has a mate and a physically free tip outside, of opposite signs.
The mates are distinct, as are the positive tips by hypothesis
and the negative tips by square-freeness at $O_3$. No mate is
a tip, since the mates are saturated and the tips physically free.
Deleting the body releases all the mates. Thus the contacts are
distinct, free and of degree two in $H$. Take the two at each
leaf as a row. The poles, outer vertices and body leaves together
have charge $-d+1-(3-d)=-2$. Thus $H$ is balanced, and deletion
removes one match per pole and one per leaf.

Allow an arbitrary rephasing of $H$ from now on. The contacts
remain free with their original signs, and the charge and cost
of $H$ are unchanged.
For either sign $s$, the \emph{standard phase} gives two outer
vertices sign $s$, the third sign $-s$, each leaf and triangle
corner the sign opposite its $O_i$, and each singleton sign $-s$.
The same count gives charge $-2s$ on the body, with one seam
match per leaf and one match per pole, so the cost stays $m-2$.
The two majority outer vertices are free. Each of their body
leaves has one matching seam and one free tip. Their corners on
a triangular pole are mates with the third corner free, and a
singleton is mated to the exceptional outer vertex. Thus the
majority vertices are linked good centers. Each outer vertex
can therefore be made a fork center by Lemma~\ref{lem3.5}, so
the whole body lies in $G$. All matches
of $H$ survive deletion of any of these stars; in particular
Lemma~\ref{lem3.4}(3) applies to saturated paths in $H$.

If a change in $H$ flips vertices of old sum $b$, we need body
charge $2b$. A contact receiving an equality needs a proper seam.
Flipping just one contact of old sign $s$ in a row makes both signs
$-s$, so we must give its leaf sign $s$, protecting both contacts.
We use the following choices.
\begin{itemize}
\item For charge $2s$, the standard phase with parameter $-s$
gives leaves of sign $s$ on any two branches and $-s$ on the third.
\item For charge zero with one such flip or a second flip of
opposite sign on another row, put the affected rows on majority
branches in the standard phase with parameter $s$. They may be
on the same branch. Change just the first leaf to $s$. This
adds $2s$ and matches that leaf, now with two proper seams, to
its formerly free $O_i$. The second leaf, if needed, already
has sign $-s$.
\item In a $T$ body, for charge $4s$ take all outer vertices
$-s$, all leaves $s$ and the pole $s$ or $s,s,-s$. The three
branches contribute $3s$ and the pole $s$; only a minority corner
agrees with its outer vertex.
\end{itemize}
For either sign $s$, the body admits an admissible signing of charge $2s$
in which one specified leaf has sign $-s$ and all other leaves have sign $s$.
Both seams at the specified leaf are proper provided that its two contacts have
sign $s$. For an $S$
body use the first choice. For a $T$ body use the last, facing the
specified branch with sign $s$ so its outer vertex is free, then
change the specified leaf.

We claim that in any standard phase with $O_i$ in the majority
of sign $s$, every contact $p$ of sign $s$ on branch $i$ is a
passive pin in the fork at $O_i$. Otherwise $p$ is good by the
opening argument of Lemma~\ref{lem3.8}. Its two neighbors in $H$
are therefore saturated in $X$ and not mates by Lemma~\ref{lem3.5}.
Neither is the sibling of $p$, which is mated to the body leaf
at $p$, another arm of the good center $p$. Both neighbors have
free tips in $H$. Indeed, if either is a contact, its only edge
to the body is its match, since it is free in $H$ and saturated
in $X$. The tips are distinct by square-freeness.
Flip $p$ and these two neighbors in $H$, of sum
$-s$. Each neighbor loses any mate in $H$ and receives its tip.
Give the leaf at $p$ sign $s$ and all others $-s$, possible at
charge $-2s$ by the preceding observation. The row of $p$ now
has signs $-s,-s$ since its sibling did not flip. Every other
receiving contact has new sign $s$: it is either a flipped
neighbor or an unflipped tip. Thus all recipients are protected,
giving a balanced sink and proving the claim.

For each contact we can choose a phase in which its outer vertex
has the contact's sign and is in the majority.
Since matches of $H$ survive deletion of the
corresponding star, every contact is passive in $H$.
Nor can $p$ meet a contact on another branch. Choose that branch
also in the majority.
The other contact has sign $-s$, so its matching seam survives
deletion of the star at $O_i$, contrary to the claim. An edge
between rows on one branch can only join the two rows of a $T$
branch. Flip its ends. Their spares are free and of opposite signs;
each spare that is a contact is its endpoint's sibling, since
the opposite sign in the other row is already used. The zero-charge
choice therefore gives a balanced sink.

These arguments hold under every rephasing of $H$. We may now
apply Lemma~\ref{lem3.6}, since every component meets a contact
by connectivity. In (a) some body leaf has degree three in $G$, or
$G$ itself would be an excluded template. Give its branch
majority sign $+$ in the standard phase. Lemma~\ref{lem3.7} at
this negative leaf raises the charge from $-2$ to zero.
In (b) use the zero-charge choice if $b=0$. Otherwise all flipped
contacts have old sign $b$ and lie on at most two branches, so
the first choice gives their leaves sign $b$. This protects all
receiving siblings.

In (c) the contacts at $u$ have sign $s$ on distinct rows.
Flip $u$ and all its neighbors for a $T$ body; for an $S$ body
omit one adjacent contact. The old sum is $2s$ or $s$, respectively.
Each flipped saturated neighbor loses its mate (two such neighbors
are not mates) and takes its free noncontact far tip. A flipped
contact receives its free spare, a sibling if a contact. These
recipients of sign $-s$ are distinct by square-freeness. Use
the charge-$4s$ choice for $T$. For $S$ each branch has only one
row, so in the charge-$2s$ choice we give sign $-s$ to the leaf
at the omitted contact, which receives $u$, and $s$ to the other
two leaves. Thus every receiving contact is protected,
giving a balanced sink in all cases.
\qed

\bigskip

From here through Section~5, the proposed flips are simultaneous, with old
sum $-1$, and would therefore balance the qualifying sink.
We record two facts about a shared arm $k$ of centers $C,D$.
\begin{itemize}
\item If its mate is a negative port $t$, each saturated
neighbor $r$ of $t$ in $F$ has a physically free far tip.
Indeed $t$ is a pin in both forks, and the other proper neighbor
of $r$ cannot be an arm since $r$ is saturated. It is free in
both star exteriors by Lemma~\ref{lem3.4}(1), so any mate would be the only
common deleted vertex $k$, already mated to $t$.
\item If the remaining arms are mated across the stars in pairs
$ab,AB$ with $a,A$ at $C$, then $a,B$ must have the same tip.
Otherwise flip $C,D,k,a,B$. The three old matches disappear,
$b,A$ receive $D,C$ respectively, and $a,B$ receive distinct
free tips. Neither tip is $C$ or $D$ since $k$ is the only
shared arm of this pair of centers.
\end{itemize}

\begin{lem}\label{lem4.2}
Every positive port is passive in $F$. If such a port $p$ is
incident with more than one seam, then
it is adjacent to exactly two arms $a,b$. These arms are private,
have distinct owners $C,D$ and are mates. The third neighbor of
$p$ is physically free and is not a port.
\end{lem}

\pf
Passivity was proved at the start of the section.
If $p$ meets two arms $a,b$, they are private since one proper
incidence is at $p$, with different owners $C,D$ by square-freeness.
A third arm would make $p$ good and linked to $C$, contrary to
$p\notin K$. Thus its third neighbor $t^-$ lies in $F$. If $t$
is physically free, it is a nonport since negative ports are
matched. In this case $a,b$ must be mates, for otherwise flipping
$p,a,b$ gives distinct free recipients $t,C,D$ and balances the sink.

It remains to rule out a physically saturated $t$. Its other
proper neighbor $r^+$ must be saturated or $p$ would be good
and linked to $C$. Since $p$ is passive in
$E_C,E_D$, the mate of $t$ must be deleted in both stars and so
is their shared arm $k$. Thus $r$ has a physically free far tip
$u$ by the first fact above. Unless $a,b$ are mates, flip
$p,a,b,t,r$ with recipients $C,D,u$.

Hence $ab$ is a match. Write $A,B$ for the remaining arms at
$C,D$. They cannot be mates by the second fact above: $p$ is
the tip of $a$ but cannot meet $B$ by degree.
We show that the tips of $A,B$ differ. If they had a common port, its third
neighbor could not be free: the first case above would force
$AB$ to be a match. By passivity in both star exteriors this
neighbor must be mated to the common arm $k$, so it is $t$.
But $N_X(t)=\{p,k,r\}$, and $r$ is saturated while the common
port must be free and distinct from $p$.

The only other possible common tip is a center $E$ of $K$, with
arms $A,B$ and a third arm $J$. Flip
\begin{align*}
 C,a,p,t,r,A,\qquad E,B,J .
\end{align*}
The first six vertices have old sum zero and the last three
sum $-1$. Now $Ck,bp,DB$ are matches, replacing $kt,ab$ and
the match at $B$. The edges at $E$ remain proper. The arms
$A,B,J$ all lose their old mates, since none are mated to one
another by Lemma~\ref{lem3.5} and the only other flipped
negative vertices $a,t$ have mates $b,k$. The only remaining
outside recipients are $u$ at
$r$ and the free positive tip of $J$. This tip is neither $C$
nor $D$, since $E$ already shares an arm with each, and cannot
be $p$ by degree. Thus we obtain a balanced sink.

Now apply Lemma~\ref{lem4.1} to $C,D,t$, with singleton $k$
and triangle $abp$. The remaining arms $A,B$ are distinct
nonmates with distinct tips, and $r$ is saturated with free
neighbor $u$. This excludes the last case.
\qed

\section{Negative ports}

By Lemma~\ref{lem4.2}, every positive port is passive in $F$.
We show that an active negative port forces two pentagons sharing an edge,
with the signing and contacts described below. We call this entire
configuration a \emph{seed} and write $ij$ for the edge $z_i z_j$.

\begin{lem}\label{lem5.1}
If some negative port is active in $F$, then $X$ has a sink $\sigma$ of
charge $2$ and cost $m-2$ with an induced subgraph on
$z_0,\ldots,z_9$ whose edges are
\begin{align}
 01,\ 02,\ 03,\ 14,\ 25,\ 36,\ 37,\ 46,\ 57,\ 48,\ 59 .
 \label{eqn3}
\end{align}
The eight edges leaving this subgraph have distinct ends outside
it, all free in the exterior. Table~\ref{tab1} gives the signs of the ten vertices and of
these eight contacts. The \emph{owner} of a contact here is its
unique neighbor in the subgraph, identified by its index.
\begin{table}[H]
\centering
\caption{The signs of the vertices of the seed and their exterior neighbors.}
\label{tab1}
\medskip
\small
\setlength{\arraycolsep}{4.5pt}
\renewcommand{\arraystretch}{1.11}
$\displaystyle
\begin{array}{ccccccccccc}
\hline
 i&0&1&2&3&4&5&6&7&8&9\\ \hline
 \sigma(z_i)&-&+&+&+&+&-&-&+&-&+\\ \hline
\end{array}
 \qquad
 \begin{array}{ccccccccc}
\hline
 \text{Owner}&1&2&6&7&8&8&9&9\\ \hline
 \text{Contact sign}&-&+&+&-&-&+&+&-\\ \hline
\end{array}
$
\end{table}

The exterior is balanced, and $z_0$ is a good negative center.
\end{lem}

\pf
As in Section~4 we list the new matches for each proposed flip.
Write $Y'$ for the tip of an arm $Y$ at a specified center.
Tips at one center are distinct by square-freeness. At different
centers, if one arm is private, a common tip is a repeated port,
so the arms must be mates by Lemma~\ref{lem4.2}.

Let $q$ be an active negative port mated to an arm $A$ at $C$.
Write $B,J$ for the other arms at $C$. Both proper neighbors of
$q$ are positive and lie in $F$, since adjacency to a center in
$K$ would make $q$ an arm. Their matches, if any, survive in $F$
and in every $E_D$ with $D\in K$ since no positive match meets $U$.
For any saturated
neighbor $t$ of $q$ its far tip $f_t$ is free in $E_C$ by
Lemma~\ref{lem3.4}(1). It cannot be an arm, since $t$ is saturated.

\medskip

\noindent{\it Determining the activity of $q$.}
Suppose both neighbors $t,u$ are saturated. They are not mates by
the elementary repair at $q$. Every center of $K$ must own $A$:
otherwise $t,q,u$ would be a proper path of saturated vertices in
its star exterior, since $q$ would retain its match $qA$,
contrary to Lemma~\ref{lem3.4}(3).
Thus $K=\{C,D\}$ since $x\ge2$ and $A$ has just two proper
neighbors. The other arms $L,R$ of $D$ differ from $B,J$ by
square-freeness. All four are private. Both $f_t,f_u$ are physically free by the
first fact about shared arms in Section~4.

Some match, say $BL$, joins the pairs. Otherwise the four arms
have distinct tips and Lemma~\ref{lem4.1} applies to $C,D,q$
with singleton $A$. A second match $JR$ is impossible by the
second fact about shared arms, since $J,L$ are nonmates with
distinct tips. Flip
\begin{align*}
 C,D,A,J,B,R,q,t,u .
\end{align*}
Now $Aq$ survives, $L$ loses $B$, and the new matches are
$DL,BB',JJ',RR',tf_t,uf_u$. The three positive tips are
distinct since none of these private arms are mates, and the
negative tips differ by square-freeness at $q$, a contradiction.

Hence $q$ has just one saturated neighbor $t$ in $F$. Its other
neighbor $r$ there is physically free.
The elementary repair forces $r$ to be a positive pin on another
row, say at $B$. If $r$ were a good center, its arm $q$ would
need a free tip other than $r$, but both $A$ and $t$ are saturated.
Thus $B$ is private and $r$ is a port, single by
Lemma~\ref{lem4.2} since $q$ is matched. In particular $A$ is
private too: the elementary repair at a second owner's fork would
likewise force a seam at $r$, different from $rB$ since $B$ is
private. This applies to every active negative port.

Put $f=f_t$. Since $f$ is free in $E_C$, any mate of $f$ would
be a deleted arm. Then $f$ would be another active negative port,
with $t$ as its unique saturated neighbor in $F$. Flip $q,t,f$.
All three lose their mates, and the two physically free spares
at $q,f$ are distinct by square-freeness at $t$ and receive the
only new matches. This contradiction shows that $f$ is physically
free.

Write $s$ for the remaining neighbor of $r$. It is negative,
not an arm, distinct from $f$ by square-freeness at $q$ and free
in $E_C$ since $r$ is passive by Lemma~\ref{lem3.4}(2).
We need $s$ to be available when $B$ flips. Its only possible
mates are $B,J$ since it is free in $E_C$ and $A$ is mated to $q$.
Suppose $s$ is mated to $J$ and let $w$ be its neighbor other
than $J,r$. Then $w$ is positive and differs from $t$ since
otherwise $tqrs$ would be a square. If $w$ is free or mated
to $t$, flip $B,q,s,r,t$.
The new matches are $CB,sw,tf$: even a matched $w$ loses $t$.
Otherwise the match at $w$ survives in $F$, so $s$ is active
and $J$ too is private. For any
$D\in K-\{C\}$ the proper path
\begin{align*}
 t,q,r,s,w
\end{align*}
in $E_D$ retains the four matches at $t,q,s,w$ since $A,J$ are
private and positive matches survive. The free vertex $r$ is
not a pin there since its only seam is at the private arm $B$.
No two path vertices are mates, contrary to Lemma~\ref{lem3.4}(3).
Thus $s$ is free or loses $B$ when $B$ flips.

\medskip

\noindent{\it Following a link.}
Since $x\ge2$, there is a link from $C$ to another center of $K$.
Only $B,J$ can supply it, since $A$ is private and mated to $q$.
Among all such links from $C$, first look for a match from $B$,
then for a shared $J$, and finally for a match from $J$.
In the last case $J$ is private and $B$ is mated to no arm
of another center in $K$. Write $D$ for the chosen center,
$L$ for its linking arm (possibly $J$ itself) and $M,N$ for
its other arms.

Unless $BL$ is a match and $D$ also owns $J$, flip
\begin{align*}
 q,t,r,B,\quad D,M,N,\qquad
 \text{adding $C,J$ exactly when the link is through $J$.}
\end{align*}
The first four vertices and the optional pair each have sum zero;
$D,M,N$ have sum $-1$. In all cases $r,t$ receive $s,f$,
respectively. Indeed $s$ is free or loses $B$, and $f$ is free.
At $C$ the new match is $CB$ for a link through
$B$, and $CA$ for a link through $J$ since $A$ loses $q$.

At $D$ the two arms $M,N$ receive their distinct free tips.
Neither tip is $r$ (single), $t$ (saturated) or $C$ (the only
possible shared arm is $J$, then $L$). For a link by a match,
$DL$ replaces that match; for a shared $J$ the edge $DJ$ stays
proper. Only a link by the match $JL$ also gives $JJ'$. In this
case $J$ is private by priority, so $J'$ differs from $M',N'$
since $J$ is mated to $L$. No flipped arms are mates: within a
star use Lemma~\ref{lem3.5}, and across stars each flipped arm
at $C$ is either shared, mated to $L$, or has no mate at $D$.
This accounts for all new matches, again a contradiction.

Thus $BL$ is a match and $J$ is shared with $D$. Denote the
third arm of $D$ by $M$. Since $B$ is mated to $L$, the vertex
$s$ is physically free. Put
\begin{align*}
 (z_0,z_1,\ldots,z_9)=(C,A,J,B,q,D,r,L,t,M).
\end{align*}
These vertices have the edges in \eqref{eqn3}. In the owner order
of Table~\ref{tab1} the remaining incidences lead to
$A'$, the mate of $J$, $s$, $L'$, the mate of $t$, $f$, the
mate of $M$, and $M'$. All lie outside: the three free positive
tips are not $t$, $r$ is single, and no further arm is shared
by $C,D$. The free negative vertices $s,f$ are not arms or $q$.
The arms $J,M$ cannot be mates by Lemma~\ref{lem3.5}, and
all other listed negative vertices already have mates.
The positive mate of $t$ differs from the three free tips.
Here $L'\ne M'$ by square-freeness at $D$, and $A'$ differs
from both by Lemma~\ref{lem4.2} since $A$ is private and mated
to $q$. The negative
mates differ from each other and from $s,f$. Thus the body is
induced and deletion leaves eight distinct free contacts.

The four positives $C,D,r,t$ and six negatives removed have
sum $-2$, leaving charge zero. Apply the involution of Section~3,
transporting the labels. The cost stays $m-2$, the charge becomes
$2$, and $C$ becomes a good negative center. This gives
Table~\ref{tab1}.
\qed

\section{Extending a strip of pentagons}

In the seed of Lemma~\ref{lem5.1} the two pentagons
$z_0z_1z_4z_6z_3z_0$ and
$z_0z_2z_5z_7z_3z_0$ in \eqref{eqn3} share the central edge
$z_0z_3$. We shall prove the following assertion.

\begin{prop}\label{prop6.1}
The graph $X$ contains no seed.
\end{prop}

We use Liu's strip of pentagons~\cite{Li26}. Here we show how
to sign a strip of any length under prescribed boundary changes.
In Section~7 we use this flexibility to extend a longest strip.

A \emph{strip} is the induced body obtained from the seed by
the extensions below. Call the ends of a seam its \emph{owner}
in the strip and its \emph{port} outside. At each stage we require
distinct ports, free in the exterior. A \emph{guard} at a port requires
its seam to be proper. Labels on the two sides are local.

\begin{figure}[ht]
\begin{center}
\includegraphics[scale=0.95]{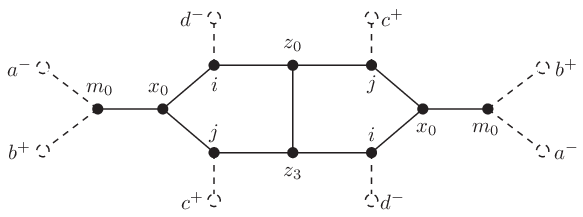}
\caption{The seed. Dashed edges are seams; open circles are exterior
ports. The right side is read in the opposite order at the central edge.}
\label{fig5}
\end{center}
\end{figure}

Deleting $z_0,z_3$ from the seed gives two components, the left
and right \emph{sides}. Their vertices are labeled, respectively,
\begin{align*}
(x_0,m_0,i,j)=(z_4,z_8,z_1,z_6)\quad\text{and}\quad
(x_0,m_0,i,j)=(z_5,z_9,z_7,z_2).
\end{align*}
In each half $x_0$ has neighbors $m_0,i,j$. At $m_0$ label the
negative port $a$ and the positive port $b$. Call them
\emph{siblings}. The ports at $i,j$ are $d,c$, respectively.
Thus the signs of $a,b,c,d$ are $-,+,+,-$ on both sides by
Table~\ref{tab1}. The left $i,j$ are joined to $z_0,z_3$ in
this order and the right $i,j$ in the opposite order
(see Figure~\ref{fig5}).

\vspace{15pt}

\begin{figure}[ht]
\begin{center}
\includegraphics[scale=0.95]{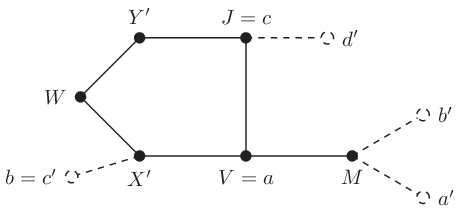}
\caption{A new cell. The former ports $a,c$ enter the body; $b$
changes its name to $c'$. Older list ports are omitted.}
\label{fig6}
\end{center}
\end{figure}

Let $X',Y'$ be the owners of $a,c$, respectively. They have a
common neighbor $W$ in the strip. Initially $(X',Y',W)=(m_0,j,x_0)$.
To extend this side by one \emph{cell}, adjoin three distinct
exterior vertices $V=a$, $J=c$ and $M$, of signs $-,+,+$,
respectively. The new edges of the induced body must be exactly
$X'V,Y'J,VJ,VM$, giving the pentagon $WX'VJY'W$. Require the
new ports $a',b'$ at $M$ to have signs $-,+$, respectively,
and the new port $d'$ at $J$ to have sign $-$. The old $b$
becomes $c'$, of sign $+$, and all other surviving ports keep
their owners and signs. Section~7 will force such an extension.
The owners of $a',c'$ are $M,X'$, with common neighbor $V$, so
the construction can be repeated. Dropping primes, after $k$ cells
the negative ports are $a$ and a list $d_0,d_1,\ldots,d_k$ in order
from the outside in, with
$d_0=d$ the current port. Thus an extension inserts a new $d_0$
and renames every old $d_i$ as $d_{i+1}$. The positive ports
are $b,c$. Except for
the siblings, all ports have different owners (see Figure~\ref{fig6}).

\vspace{15pt}

The \emph{length} of a side is its number $k$ of added cells.
If its vertex set is $U_0$, its \emph{weight} under a signing $\sigma$
is $(\sum_{v\in U_0}\sigma(v)-k)/2$, an integer since $|U_0|=4+3k$.
Here the sides exclude $z_0,z_3$. Let $U_*$ be the whole strip
and $\ell$ the sum of the two lengths. Its \emph{total weight}
is the sum of the side weights and the central contribution
$(\sigma(z_0)+\sigma(z_3))/2$, that is,
\begin{align*}
w=\tfrac12\left(\sum_{v\in U_*}\sigma(v)-\ell\right).
\end{align*}
In the initial signing of the strip each added triple $(V,J,M)$
has signs $-,+,+$. Since the exterior of the seed has charge zero,
the exterior of $U_*$ has charge $-\ell$. Reversing the signs of exterior
vertices with old sign sum $b_0$ changes this to $-\ell-2b_0$. Hence
the resulting charge of $X$ is $2(w-b_0)$. Provided the new
exterior is admissible, it suffices to sign the strip admissibly
with weight $b_0$, guarding each port matched in the new exterior.
Indeed, each unguarded port is then free in the exterior and has
only one seam. This would give a balanced sink.

A \emph{message} asserts the existence of an admissible signing
of a side with given port signs and guards. At each side vertex
we count all its incident edges, including seams, except the
attachments from $i,j$ to $z_0,z_3$. We use four end conditions:
\begin{align*}
 S&:(+,-), & N&:(-,+), &
 Y&:(+,+),\ i\text{ free}, & Z&:(-,-),\ j\text{ free}.
\end{align*}
Here the signs are in order $i,j$. A hat requires both ends free.
The weight is zero unless a subscript $+$ or $-$ specifies $1$
or $-1$. Write $H=Y_+$, $L=Z_-$, and let $T$ denote any one of
$N,Y,Z$.

We pair messages from opposite sides by juxtaposition, in either
order. The following rules apply at any side weights.
\begin{itemize}
\item Pair $S$ with $N,Y$ or $Z$. Make both attachments of $S$
proper. Since the attachments on the two sides are reversed,
only the designated free end of $Y$ or $Z$, if present, receives
an equality. The central contribution is zero.
\item If all four end signs agree, give both central vertices the
opposite sign. The central contribution is that opposite sign.
\item Pair a hatted constant pair with $N$ or with the opposite
constant pair. Choose opposite central signs so that both
attachments of $N$ are proper or the other constant pair
receives its equality at its designated free end. The hatted
side receives one equality. When both sides receive an equality,
these occur at different central vertices since the two pairs
have opposite signs. The central contribution is zero.
\end{itemize}
For example, $ST$ gives weight zero, $HH$ gives $1+1-1=1$,
and $\widehat L Y$ gives $-1$. We abbreviate one useful choice
by $\Pi$. It means that either $\widehat L$ is available or
both $S_-,Y_-$ are available. Thus $\Pi$ pairs with $H$ at weight
zero and with any of $S,N,Y$ at weight $-1$. In the second
alternative choose $Y_-$ against $S$ and $S_-$ otherwise.

For ports $a,b,c,d_i$ use capitals $A,B,C,D_i$ for a guarded
flip and lower case for a guard without a flip. Unspecified ports
are unchanged and unguarded. Write $D$ for a flipped list port
when its index is immaterial. A \emph{word} records the boundary
apart from the list. Its first symbol $*,a,b,A,B$ gives the
prescription at the siblings, with $*$ meaning none. We never
flip both siblings or guard both unchanged siblings. Flipping
one makes their signs equal, forcing both seams to be proper
regardless of the guards. Thus
the possible first symbols for an owner of sign $+$ or $-$ are
respectively
\begin{align*}
 P_+=\{*,a,B\},\qquad P_-=\{*,b,A\}.
\end{align*}
The second symbol $p,g,n,f$ specifies the sign and guard at $c$:
positive unguarded, positive guarded, negative guarded, negative
unguarded, respectively. For example $P_+(p,g)$ denotes the six
words with first symbol in $P_+$ and second symbol $p$ or $g$.

We prove the guarantees in Table~\ref{tab2} simultaneously by
induction on length. Unless specified, unchanged list ports may
be guarded. At length zero we give the signs of $x_0,m_0$;
a message before a colon specifies which choice of ends to use.
At positive length we give the signs of $V,J,M$ in the last cell
and the resulting word on the shorter side, in the order of the
displayed second symbols. The shorter list is $d_1,\ldots,d_k$
with all prescriptions retained and indices decreased by one.
Parentheses after the arrow give the inner message when needed.
A comma between messages asserts that both are available,
possibly in different signings.

\begin{table}[H]
\centering
\caption{Side signings. A dagger requires $d_0$ unguarded,
a double dagger the entire list unguarded.}
\label{tab2}
\medskip
\small
\setlength{\arraycolsep}{4pt}
\renewcommand{\arraystretch}{1.17}
$\displaystyle
\begin{array}{rllcll}
\hline
 &\text{Words}&\text{Message}&x_0m_0&\multicolumn{2}{c}{VJM\to\text{inner word}}\\ \hline
\multicolumn{6}{l}{\textit{No list flip}}\\
1&P_+(p,g)&S&-{+}&\multicolumn{2}{l}{-{+}{+}\to *p,bp}\\
2&P_-(p,g,f)&S&+{-}&\multicolumn{2}{l}{+{+}{-}\to Ag,Ag,bg}\\
3&P_+(p,n)&H&-{+}&\multicolumn{2}{l}{-{+}{+}\to *p,Bp}\\
4&P_-(p,g)^{\ddagger}&L&+{-}&\multicolumn{2}{l}{+{+}{-}\to Ag,Ag}\\
5&A(p,n,f)&Y&-{-}&\multicolumn{2}{l}{-{+}{-}\to ap,Bp,Bp\ (H)}\\
6&B(p,g)^{\dagger}&T&Z:{+}{+}&\multicolumn{2}{l}{+{-}{+}\to An,An\ (Y)}\\
7&P_-n^{\dagger}&T&N:{+}{-}&\multicolumn{2}{l}{+{-}{-}\to an\ (H)}\\ \hline
\multicolumn{4}{l}{\textit{One list flip}}&D=d_0&D\ne d_0\\
8&P_+(p,n)&T&N:{-}{+}&-{-}{+}\to an,Bn\ (H)&-{+}{+}\to *p,Bp\\
9&P_-(p,g)&\Pi&\widehat L:{+}{-}&+{-}{-}\to Af,Af\ (S,Y)&+{+}{-}\to Ag,Ag\\
10&B(p,g)&T\text{ or }\Pi&\widehat Z:{+}{+}&+{-}{+}\to Af,Af\ (S,Y)&-{+}{+}\to *p,bp\\ \hline
\end{array}
$
\end{table}

Here are the checks. At length zero $m_0$ is compatible with
the siblings by $P_\pm$. If $x_0,m_0$ agree (rows 5, 6 and 10), both
sibling signs and both end signs oppose $x_0$. Otherwise $x_0$
agrees with at most one end. At $i$ the seam to $d_0$ gives an
equality only in rows 4, 6 and 7, where it is unguarded. At $j$
the only possible equalities on the seam to $c$ are for $f$ in
row 2 or $p$ in rows 3, 5 and 8. In each case the receiving end
opposes $x_0$ and is not required free. This also shows that
row 3 gives $\widehat H$ at length zero for $n$. The sum of the
four signs is two in row 3, minus two in rows 4 and 9, and zero
in all other rows, giving the claimed weights.

For the induction, on removing $V,J,M$ the inner siblings at
$X'$ are $V,c$ and the inner port at $Y'$ is $J$. Guard $V$
if it agrees with $M$ or $J$, and $J$ if it agrees with $V$
or $d_0$. Neither can agree with both in any displayed triple.
The edge $Jd_0$ is an equality only in rows 6 and 7. Vertex $M$
is compatible with its siblings by $P_\pm$; if it agrees with
$V$, the first symbol $A$ or $B$ forces both seams proper.
To read off the inner word, equal signs at $V,c$ give $A$ or $B$;
for opposite signs record the guarded sign, if any. In the latter
case at most one is guarded in the displayed choices. We may
exchange the two sibling prescriptions since the shorter side
sees just their two seams at the same owner. For example, in
row 2 both $V,J$ are guarded positive, so $p,g$ give $Ag$ and
$f$ gives $bg$. In row 8 for $D=d_0$ both $V,J$ are guarded
negative because of $VJ$, so $p,n$ give $an,Bn$, respectively.

Restoring the triple adds $(\sigma(V)+\sigma(J)+\sigma(M)-1)/2$
to the weight without changing the end conditions. This is zero
except in rows 5 and 7 and the $D=d_0$ column of rows 8 and 9,
where it is $-1$. Thus in rows 5, 7 and 8 the message $H$
from row 3 becomes $Y$. In row 9 the choices $S,Y$ for $Af$
from rows 2 and 5 become $S_-,Y_-$.
In row 10 with $D=d_0$ the same two choices keep weight zero;
choose $Y$ for $T$. In the last column of row 10 use row 8 for
$*p$ or row 9 for $bp$. The other arrows preserve both weight
and message. In rows 1 and 2 use row 1 for $*p$ and row 2 for
$bp,Ag,bg$. Rows 3 and 4 use themselves, and row 6 uses row 5.
In the last column rows 8 and 9 each use themselves. In particular,
row 8 always gives $N$ or $Y$.

In the next lemma signs refer to the old port signs. Guard every
flipped port unless stated otherwise. Unmentioned ports stay
unchanged and unguarded.

\begin{lem}\label{lem6.2}
A strip admits signings with the following boundary prescriptions
and total weights.
\begin{itemize}
\item[(1)] Flip one or two prescribed ports of sign $s$ at weight $s$.
Unless both are list ports, one may also guard all ports of
sign $-s$.
\item[(2)] Flip one prescribed port at weight zero, or two of opposite
signs at different owners at weight zero.
\item[(3)] Given $i\in\{1,2,3\}$ ports of sign $s$, choose $i-1$ to
flip and guard all $i$ at weight $s$.
\item[(4)] Flip one prescribed port of sign $s$ without guarding it,
and guard all other ports of sign $s$, at weight $-s$.
\end{itemize}
\end{lem}

\pf
With no flips we have $S$ under any guards except both siblings
(rows 1--2), $H$ with only negative guards (row 3), and $L$
with only positive guards (row 4).

For (1), impose all opposite guards except in the two-list case.
Positive flips give $H$ on each affected side by row 3, using
$Bp,an$ or $Bn$. Use $HS$ or $HH$. For negative flips other than
two list ports, each side has a word in $P_-(p,g)$. A side
without a list flip gives both $S$ and $L$ since no unchanged
list port needs a guard. A side with one list flip gives $\Pi$.
Thus use $SL$ or $S\Pi$.
For two list flips on opposite sides without extra guards use
$\Pi$ on one side against $N$ or $Y$ from row 8 on the other.
For two list flips on one side, start with $*p$ (or $ap$ if
$a$ is also guarded). Until the first flip is reached, take
$VJM=-{+}{+}$ as in the last column of row 8: this leaves
$*p$ with unchanged weight.
At the first flip there is at least one cell left since a
second list flip is still to come. Take $VJM=-{-}{+}$, leaving
$an$ with one list flip. Row 8 now applies to the shorter side. Its $T$ loses
one unit of weight on restoration, giving weight $-1$ against $S$. Every unchanged
list port may be guarded, since no step uses a daggered row.

For (2), a single flip gives $T$ by rows 5--8 for $A,B,C,D$,
respectively. Two opposite flips at different owners on one
side are $AC,BD,CD$. Use row 5 for $An$ and row 8 for $Bp$ or
$*n$ with $D$. Pair each resulting $T$ with $S$ on the unchanged
side, also in the single-flip case. Across sides $A$ or
$B$ gives $S$ against $T$. For $C,D$ use $H$ against $\Pi$.

For (3), if both sides are represented, one side contains just
one prescribed port since $i\le3$. On this side leave all ports
unchanged, guard only the prescribed port and use $S$ by rows 1--2.
No opposite-sign guards are needed here. Flip all prescribed ports on the
other side as in (1). For positive flips use $H$. For negative
flips use $L$ if there is no list flip and $\Pi$ if there is one.
For two list flips use the last construction in (1), which gives
weight $-1$ against $S$.
Now suppose all $i$ ports are on one side. For $i=1$ use $S$
there against $H$ or $L$. For $i=2$ flip the sibling if present,
again using $S$ against $H$ or $L$; for two list ports flip
either and use $\Pi$ against $S$. For $i=3$ choose two list
ports and use the last observation in (1).

For (4) take $S$ against $H$ for $s=-$ or against $L$ for
$s=+$. For the required $S$, rows 1--2 cover sibling flips
and an unguarded flip of $c$ (word $bf$). For an unguarded
list flip follow row 1 down to it. At length zero keep
$x_0m_0=-{+}$: $i$ may agree with the flipped port. Otherwise
keep $VJM=-{+}{+}$: $J$ agrees with that port, leaving $*g$
for row 1.
\qed

\section{Excluding the seed}

\noindent\textit{Proof of Proposition~\ref{prop6.1}.}
Suppose $X$ contains a seed. Consider all strips obtained from any
seed without changing signs. Every such strip lies in $G$.
Indeed, every vertex on a cycle
of $X$ lies in $G$ and has degree three in $G$, since no edge of
an auxiliary tree lies on a cycle. This accounts for the vertices
of the two initial pentagons and of each added pentagon $WX'VJY'W$.
The remaining vertices, namely $z_8,z_9$ and each added $M$, are
neighbors of vertices on these pentagons, so they too lie in $G$.
Thus a strip of total length $\ell$ has $10+3\ell\le |G|$ vertices.
Choose one of maximum total length, allowing all choices of seed.
Write $F'$ for its exterior and use the ports as contacts.
Each port has one seam and hence degree two in $F'$. All
other exterior vertices, the \emph{nonports}, have degree three.
Activity, mates, spares and far tips refer to $F'$ unless otherwise
stated.
A rephasing of $F'$ keeps the strip fixed. By reversing a star
we mean interchanging the two native phases of a fork.
Recall that an admissible exterior flip gives a contradiction
whenever the strip can guard every receiving port at weight
equal to the old sign sum of the flip.

We first exhibit each port as a pin of a fork with star in the
strip. Use subscripts $L,R$ for the two sides. In Table~\ref{tab1},
$z_0,z_5$ are good negative centers. The arms $z_1,z_2,z_3$ at
$z_0$ have mates $z_4,c_R,z_7$ and free tips $d_L,z_5,z_6$,
respectively. The arms at $z_5$ are
$z_2,z_7,z_9$, with mates $c_R,z_3,b_R$ and free tips
$z_0,d_R,a_R$, respectively. Together the two stars account for
the pins $d_L,c_R,d_R,a_R,b_R$. Reverse the star at $z_0$. Now $z_4$ is a good
positive center, with arms $z_1,z_6,z_8$, mates $d_L,z_3,a_L$ and
free tips $z_0,c_L,b_L$, respectively. This accounts for the
remaining seed ports. Lemma~\ref{lem3.5} applies to each star. Indeed the initial
charge is $2$, and reversing a fork exchanges charges $2$ and
$-2$ while keeping cost $m-2$.

For the left side reverse also the star at $z_4$. The charge
is again two, no exterior signs change, and $z_4$ is free negative
with $z_8,z_6$ positive. Use this auxiliary signing only to exhibit
forks on the left. On the right take the analogous triple
$z_5,z_9,z_2$ in the original signing. Thus on either side we start
with a free negative $W$ and two positive neighbors $X',Y'$ owning
$a,c$, respectively. At each extension the three neighbors
$X',J,M$ of $V$ are positive and have mates $b,Y',b'$ and free
tips $W,d',a'$, respectively. Here $b$ is the old sibling of $a$.
Both $d'$ and $a'$ are physically free since they are free in
the new exterior and their only seams, to $J$ and $M$, are proper.
Thus $V$ is a good negative center in a sink of charge two and
cost $m-2$. The triple $(V,M,X')$ now plays the role of
$(W,X',Y')$ for the next extension.
The new ports $a',b',d'$ are pins of the fork at $V$ and the
new $c'$ is the old $b$. Thus every port occurs as a pin of a
fork whose star lies in the strip.

These forks persist. Indeed, adding cells changes no signs, and
the auxiliary signings differ from the original only on the seed.
In each signing, a rephasing of $F'$ preserves the cost and charge
of $X$, all signs and matches on the strip and its seams, and the
freeness in $F'$ of the current ports. Thus every indicated center
is still good: its arms lie in the strip and each tip lies there
or is a current port. Lemma~\ref{lem3.5} still gives a fork.
Each of these fork exteriors contains $F'$ as an induced
subgraph with the same signs. Saturated vertices of $F'$ are
nonports and retain all three neighbors and their mates in each
fork exterior. Hence under every rephasing the ends of a proper
path of three saturated vertices in $F'$ are mates by
Lemma~\ref{lem3.4}(3). For any port use a fork in which it is
a pin. Its two neighbors in $F'$ are exactly its two neighbors
in that fork exterior. Thus a saturated neighbor has its other
proper neighbor free by Lemma~\ref{lem3.4}(1), and two saturated
neighbors cannot be mates by the elementary repair in that fork.

We now classify active ports under any rephasing. A port of
sign $s$ cannot have two saturated neighbors: flip all three,
of sum $-s$. Both neighbors lose their mates and receive their
free far tips of sign $s$, distinct by square-freeness.
The port remains free, and all possible receiving ports have
old sign $s$, so Lemma~\ref{lem6.2}(4) applies.

Call the unique saturated neighbor of an active port its
\emph{midpoint}. Its far tip is a port precisely when two
active ports share the midpoint. In that case both ports
have the same sign $s$. Unless both are list ports, flip the
two ports and the midpoint, of sum $s$. The midpoint loses its
mate and the ports receive their free spares, distinct by
square-freeness and of sign $-s$. Lemma~\ref{lem6.2}(1)
allows all required guards.

Thus a midpoint is unshared or joins two list ports. In either
case flip one active port and its midpoint, of sum zero. The
port receives its free spare and the midpoint exchanges its
mate for its free far tip. Guard the flipped port and any
recipient that is a port; a sibling of the flipped port is
automatically protected.

For a flipped list port, its spare is the only possible
positive guard. If this guard is on the same side, row 9 of
Table~\ref{tab2} gives $\Pi$ there against $H$ on the other
side. Otherwise use $T$ from row 8 against $S$. Both choices
allow the far tip to be a list port on either side. Hence list
ports are passive and every midpoint is unshared.

For the other ports only a spare on the same side can obstruct
$T$ against $S$. A flip at $a$ gives $Y$ unless $c$ needs
guarding; one at $b$ gives $T$ unless $d_0$ needs guarding.
A flip at $c$ allows any one negative guard. For a guard
farther down the list than $d_0$ use row 7 for $T$. For a guard
at $a$ or $d_0$, row 3 gives $\widehat H$ against $L$ at length
zero. At positive length take $VJM=-{+}{+}$ as in row 3.
This leaves $Bp$ on the shorter side. Its first list port was
$d_1$ and is unguarded, so row 6 gives $T$ against $S$.
Thus the only possible pairs (active port, spare) are
\begin{align*}
                  a\longrightarrow c,\qquad b\longrightarrow d_0
\end{align*}
on one side. In particular each spare is passive and determines
its active port uniquely.

We claim that \emph{two adjacent passive ports must be siblings},
even in the presence of active ports. In the following list only,
the subscripts $i,j$ on $a,b,c$ denote the two distinct sides
of the strip ($i\ne j$), and $d$ denotes any list port.
An edge between ports must join opposite signs. For a proposed
edge between passive ports of different owners, flip its ends.
Their spares in $F'$ are free and of opposite signs, hence
distinct. Guard both ends and each spare that is a port, omitting
automatic sibling guards. The required weight is zero. We shall
augment this flip in just one case.
\begin{itemize}
\item Any edge $a_i b_j$ or $a_i c_j$ has passive ends, since
neither is allowed at an active port. An edge $a_i b_j$ forces $a_i c_i$: otherwise $Ap$ on
side $i$ gives $Y$ and the $B$ side gives $S$. An edge $a_i c_j$
forces $a_i b_j$: otherwise $b_j$ needs no guard and we can
use $S$ on the $A$ side and $T$ on the $C$ side when the
latter needs no negative guard. If it needs the negative spare
guard, use $T$ or $\widehat H$ as in the unshared case. The $A$ side
then has $S,L$, even if $c_i$ needs guarding: the only
possible negative spare guard is on the $C$ side, so the list
on the $A$ side is unguarded as required for $L$. Thus $a_i c_j$ is
impossible, since it would force three exterior neighbors at $a_i$.
\item An edge $a_i c_i$ with $a_i$ passive gives $An$ and hence $Y$, even with a list
guard. The other side permits $S$ unless both $a_j,b_j$ need guards.
That would require $c_i a_j$, just excluded. This also excludes
$a_i b_j$, since it forces $a_i c_i$ with $a_i$ passive.
\item For $b_i d$ with $b_i$ passive, the only possible negative guard other than an
automatic sibling guard is at a list port. On the same side $Bp$
with $D$ gives $T$ by row 8; if $c_i$ also needs guarding, $Bg$ with $D$
gives $T$ or $\Pi$ against $S$ or $H$, respectively. Indeed
the positive spare guard is then at $c_i$, so the other side
permits $H$. For opposite sides a positive guard on the $D$
side gives $\Pi$ against $H$, since the $B$ side then has $Bp$
with at most list guards. Otherwise take $T$ on the $D$ side
against $S$.
\item Only $c_i d$ remains. The spare at $c_i$, if a port, is
$a_i$ or a list port. On opposite sides the spare at $d$ cannot
be $b_i$: the preceding case would force $b_i$ active, with
its spare on its own side. Thus the $C$ side gives $H$ and
the $D$ side gives $\Pi$, even with a positive guard there.
On one side $*n$ or $an$ with $D$ gives $T$ against $S$, unless
the spare at $d$ is $b_i$. In that event $b_i$ is active by
the preceding case. Flip $b_i$ and its midpoint as well, adding
zero to the old sum. Now the path from $c_i$ through $d,b_i$
to the midpoint stays proper. The midpoint loses its mate and
receives its free nonport far tip; $c_i$ receives its spare.
These recipients have opposite signs. Since the spare of
$b_i$ is prescribed, $d$ is the first list port on side $i$.
The flip of $b_i$
automatically protects $a_i$, and $Bn$ with $D$ gives $T$ by row 8
against $S$.
\end{itemize}

Consequently the only edges between ports of different owners
are those from active ports to their prescribed spares. This
description holds after every rephasing. Suppose now that all
ports are passive in the original exterior. There is then no
edge between ports of different owners, so all ports stay passive
under rephasing, since their edges, signs and owners are fixed.

Apply Lemma~\ref{lem3.6} to $F'$, grouping the ports by owner.
Each row is either a single port or a pair of siblings of opposite
signs. Every component meets a port, and the two restrictions
proved above and passivity under rephasing give the remaining
hypotheses.

In Lemma~\ref{lem3.6}(a) consider the owner of $d_0$ on either side.
It has just one seam and lies on a pentagon: it is $z_1$ or $z_7$
at length zero, and the most recent $J$ otherwise. Hence $d_0$
belongs to $G$. Let $W_0$ be the component of $F'$ containing
$d_0$. Since no path joins different rows, the seam at $d_0$ is
the only edge leaving $W_0$. The rephased exterior together with
the original strip is still a sink. Every original leaf lies in the strip,
since otherwise its match to an auxiliary root would lie in the
properly signed exterior. Thus $F'$ has no edge between an original
vertex and an auxiliary one. Since $d_0\in V(G)$, the component
$W_0$ lies entirely in $G$ and is finite.
Every vertex of $W_0$ has degree three in $G$, so
\eqref{eqn2} gives $3\sum_{v\in V(W_0)}\sigma(v)=\sigma(d_0)=\pm1$,
a contradiction.

In Lemma~\ref{lem3.6}(b) write $b_0$ for the old sign sum of the flipped set.
The required weight is $b_0$. With no port flipped we can use
the two native phases of the fork at $z_0$, of weights $1,-1$
since the added cells contribute exactly $\ell$ to the sign sum.
For one or two flipped ports apply Lemma~\ref{lem6.2}(1),(2). Every receiving sibling is automatically protected.

In Lemma~\ref{lem3.6}(c) all $i$ ports at $u$ have sign $s$ and different owners.
By Lemma~\ref{lem6.2}(3) we can leave one of the $i$ ports
unchanged, flip the other $i-1$ and guard all $i$ at weight $s$.
Also flip $u$ and its $3-i$ saturated neighbors. Thus we flip
$u$ and exactly two of its neighbors, of total old sum $s$.
The unchanged port receives $u$. Each flipped saturated neighbor
loses its mate, since for $i=1$ the two are not mates. The only other
recipients outside the flipped set are
the two spares or far tips, one for each flipped neighbor of $u$.
They are free by passivity or (c), and distinct by square-freeness
at $u$. Within the flipped set, $u$ receives just the omitted port
and each flipped neighbor receives only its spare or far tip. Any spare that is a
port is a protected sibling. This rules out the last alternative.

We have proved that the original exterior of the chosen strip
has an active port. For $b\to d_0$ with
$\ell>0$ flip $b$, its unshared negative midpoint and $d_0$, of sum
$-1$. The spare at $d_0$ and the midpoint's far tip are positive
and free by passivity and the definition of an unshared midpoint,
and distinct by square-freeness at $b$. Neither is a port: a
second port at $d_0$ would have to be active, but only this $b$
can have spare $d_0$. We need $Bp$ with $D_0$. Let $k$ be
the length of the side containing $b$. If $k>0$, take
$VJM=+{-}{+}$, leaving $Af$ with no change of weight, and use
$S$ against $L$. If $k=0$, row 10 gives $\widehat Z$ on this
side. The opposite side has length $\ell-k>0$, so there take
$VJM=+{-}{-}$ for $*p$ with $d_0$ unguarded. This leaves $An$
with a weight change of $-1$, hence $Y_-$. Opposite central signs
give an equality at the free $i$ of $Y_-$ and at one free end
of $\widehat Z$, giving total weight $-1$.

For $b\to d_0$ with $\ell=0$, apply the sign-reversing involution
of Section~3 and transport the labels. Relabel by
\begin{align*}
        (z_1\ z_2)(z_4\ z_5)(z_6\ z_7)(z_8\ z_9).
\end{align*}
This preserves \eqref{eqn3} and takes $(a,b,c,d)$ to
$(b,a,d,c)$ on the opposite side. The resulting sink has charge $-2$ and cost $m-2$.
Its signs differ from Table~\ref{tab1} only on $z_0,z_1,z_2,z_3$,
and $z_0$ is still a good center, now positive. Reverse its star
to restore Table~\ref{tab1} and charge two, leaving the new
exterior fixed. The active pair is now $a\to c$. This new seed is also a longest
strip since $\ell=0$, so the same restrictions on active ports apply.

For $a\to c$, absorb $V=a$, $J=c$ and the unshared positive midpoint
$M$ at $V$. The new internal edges are precisely $X'V,Y'J,VJ,VM$:
each old port had one seam, $M$ had none, and $JM$ would contradict
the old exterior freedom of $J$. The free negative far tip $a'$ and
old positive mate $b'$ of $M$ were not ports, since the midpoint is
unshared and $b'$ was saturated. The old $b$ becomes $c'$ and all old list ports remain.
The remaining neighbor $d'$ of $J$ is negative, outside the body,
different from $V$ by simplicity and from $a'$ by square-freeness.
It was free by passivity of $J$. It cannot have been a port:
as $J=c$ has no sibling, the edge to it would require a second
active port with spare $c$, whereas only $V=a$ can have this
spare. Thus all new ports are distinct and free in the new
exterior: $b'$ loses $M$, and $a',d'$ were free. No signs
change. Since the absorbed signs are $-,+,+$, the exterior charge
decreases by one. The two native phases at $z_0$ still have
charges $\pm2$ and cost $m-2$.
The new owners $M,X'$ have common neighbor $V$, as required.
We have therefore obtained a strip of length $\ell+1$, contrary to
the choice of $\ell$.
\qed

\section{Completion of the square-free proof}

We return to the qualifying sink chosen in Section~3. Recall that
$K$ is a largest component of linked good positive centers, $x=|K|$,
$U$ consists of the centers in $K$ and all their arms, and $F=X-U$.
By Lemma~\ref{lem3.9} the following arguments also apply after
any rephasing of $F$.

\begin{lem}\label{lem8.1}
Every port is free and passive in $F$. If two ports are adjacent,
they are single and incident with the same private arm. Their
remaining neighbors in $F$ are free nonports.
\end{lem}

\pf
All ports are free in $F$ by the definition of $U$. By
Lemma~\ref{lem4.2}, every positive port is passive. An active
negative port would yield a seed by Lemma~\ref{lem5.1}, contrary to
Proposition~\ref{prop6.1}. Hence an edge joining two ports has a
positive end $h$ and a negative end $q$. The port $q$ is single
since its seams are matches. By Lemma~\ref{lem4.2}, $h$ is also
single, with its seam at a private arm $B$ of $C$. If the other
neighbor of $h$ in $F$ were also a negative port, $h$ would be a
good positive center sharing $B$ with $C$.
Indeed, both negative ports are matched to arms and have free
positive tips by passivity, and $B$ has the free tip $C$. This
contradicts maximality. Thus the other neighbor of $h$ is a free
nonport. If $q$ is not mated to $B$, flip $B,h,q$, whose sum is
$-1$. The two old matches at $B,q$ are lost. The new recipients
are $C$ and the two spares at $h,q$, that is, the neighbors of
$h$ and $q$ in $F-\{h,q\}$. The spare at $h$ is a
free nonport, and that at $q$ is free in $F$ and positive, hence
physically free even if it is a port. They have different signs
and neither belongs to $U$. Thus the three new monochromatic edges
form a matching and the signing is balanced, a contradiction.
Hence $q$ is mated to $B$, and any further positive port
adjacent to $q$ would also have to meet $B$,
whose incidences are exhausted. The remaining neighbor of $q$ is
free by passivity.
\qed

\bigskip

We call adjacent ports \emph{twins}. If just one flips, giving
their common arm the old sign of the flipped port protects both
twins, since they now have the same sign.

We record a constraint that will serve both in Lemma~\ref{lem8.2}
and in the final argument. Suppose two centers $C,D$ of $K$ have
arms $a_1,a_2$ and $b_1,b_2$, respectively, with matches
$a_1b_1,a_2b_2$. These are distinct matches, since otherwise
$C,D$ would share two arms and lie on a square. Suppose at least
one of the four arms is private, say $a_2$ after relabeling.
The remaining arms of $C,D$ cannot be
\begin{itemize}
\item[(i)] a single shared arm $k$, or
\item[(ii)] two arms $k,r$ meeting the same positive port $p$.
\end{itemize}
The positive tips of $a_2,b_1$ are distinct: a common tip would
be a port since $a_2$ is private, forcing these arms to be mates
by Lemma~\ref{lem4.2}. This rules out (i) by the second shared-arm
fact in Section~4. In (ii) flip $C,D,a_2,b_1,k,r,p$. By
Lemma~\ref{lem4.2}, $kr$ remains a match and $p$ receives only
its free negative nonport neighbor. The other new matches are
$Ca_1,Db_2$ and the edges from $a_2,b_1$ to their free tips.
Neither tip is $p$, whose two seams are prescribed. Nor can $a_2$
also belong to $D$, for it is mated to $b_2$; similarly $b_1$
cannot belong to $C$ by Lemma~\ref{lem3.5}. Hence the new
equalities are disjoint. The three positive and four negative
vertices flipped have old sum $-1$, giving a balanced sink,
a contradiction.

\begin{lem}\label{lem8.2}
The exterior $F$ contains a monochromatic edge.
\end{lem}

\pf
Suppose $F$ is proper. Then every match of the chosen sink
$\sigma$ meets an arm and hence is negative. In fact there are
exactly three matches. Since the auxiliary vertices have their
reference signs, we have
\begin{align*}
 -6=3Q(\sigma)
 &=\sum_{uv\in E(G)}(\sigma(u)+\sigma(v))
   +2\sum_{\substack{v\in V(G)\\d_G(v)=1}}\sigma(v)
 =-2c(\sigma).
\end{align*}
Indeed, the first sum counts the signed degrees in $G$, with
only matches contributing. The second corrects the degrees at
the leaves, counting exactly the remaining matches, one to an
auxiliary root at each leaf.

By Lemma~\ref{lem3.5} the arms of each center in $K$ use all
three matches, one end of each. Counting incidences between
centers and the six ends gives $3x\le 2\cdot6$, since an end has
at most two owners. Thus $2\le x\le4$.

If $C,D$ share an arm, it is their only shared arm by
square-freeness. On the other two matches they use opposite
ends. By (i) none of these four arms can be private. Thus
$C$ shares its three arms with three distinct centers, so $x=4$.
All six ends now have two owners, one arm for each pair of
centers. Mated arms have disjoint owner pairs by Lemma~\ref{lem3.5}.
All incidences in $U$ are accounted for, so $X=G=G[U]$ by
connectivity. Map $C_i$ to $\{i,5\}$ and the arm at $C_i,C_j$ to
$[4]\setminus\{i,j\}$. Adjacency is exactly disjointness,
giving the excluded Petersen graph.

Without sharing, $3x\le6$. Since $x\ge2$, there are exactly
two centers and all six ends are arms in $G$. Any leaf of $G$
would be matched to an auxiliary root, contradicting this count.
Thus $X=G$ and in particular $F$ is finite. Write $C,D$
for the centers and $a_1,a_2,a_3$ and
$b_1,b_2,b_3$ for their respective arms, mated in pairs $a_ib_i$.
All ports are positive. Let $p_i$ and $q_i$ be the tips of $a_i$
and $b_i$, respectively. Square-freeness gives distinct tips
within each list. If $p_i=q_j$, Lemma~\ref{lem4.2} gives $i=j$,
and the other two matches then contradict (ii). Thus all six tips
are distinct. The charges of
$U$ and $F$ are $-4$ and $2$.

If no component of $F$ meets both lists, the union of the
components meeting the first list has charge one by~\eqref{eqn2}:
its three seams all have positive ends in $F$. Reverse this union,
give $C$ negative sign and its arms positive signs, and keep $D$
positive with negative arms. Both $F$ and $U$ are now balanced,
all seams are proper and all three edges $a_ib_i$ are proper.
This gives a balanced sink.

Otherwise take a shortest path in $F$ from some $p_i$ to some
$q_j$, preferring $i\ne j$ in case of ties.
Flip the path. Its old sum is one, so $F$ is now balanced.
There is no internal port by minimality. Both ends have degree
two in $F$, so each path vertex has at most one neighbor in $F$
off the path. If a vertex off the path in $F$ met it twice, the
two positions would be at even distance, giving a square at distance two and
a shorter path otherwise. Thus the new equalities in $F$ form
a matching.

If $i\ne j$, give positive signs to $C,D,a_i,b_j$ and negative
signs to the remaining arms. The two flipped ports have proper
seams, as do all other ports. The only internal equalities are
$Ca_i,Db_j$ and the remaining pair $a_kb_k$, where
$k\notin\{i,j\}$.

Finally suppose every shortest path has equal endpoint indices.
Write our path as $p_1=v_0,\ldots,v_d=q_1$. If another port
$p_h$ meets $v_t$, minimality gives $1+d-t\ge d$, so $t\le1$.
Since $p_h,p_1$ are both positive and $F$ is properly signed,
$t\ne0$. Thus $t=1$, and replacing $p_1$ by $p_h$ gives a shortest
path with unequal indices. The same argument at $q_1$ excludes
every other $q_h$. Hence no other port meets the path.
Give positive signs to $a_1,a_3,b_1,b_2$ and negative signs to
the other vertices of $U$.
The internal equalities are $Ca_2,Db_3,a_1b_1$. The seams at
$p_1,q_1$ are proper. Only $p_3,q_2$ receive
equalities across the boundary. They are distinct and still free
in $F$. In either choice of
indices $U$ is balanced, giving a solution and completing the
contradiction.
\qed

\bigskip

We are now ready to complete the proof of Theorem~\ref{theo2.2}.

\bigskip

\noindent\textit{Proof of Theorem~\ref{theo2.2}.}
Apply Lemma~\ref{lem3.6} to $F$, taking the ports as contacts,
the twin pairs as two-element rows and the remaining ports as
singleton rows. The restriction to $F$ is admissible. By
Lemmas~\ref{lem4.2} and~\ref{lem8.1} the single and repeated ports
are free of degree two and one, respectively. Twins have opposite
signs, no edge joins different rows and all nonports have degree
three. Every component meets a port by connectivity.
Under every rephasing Lemma~\ref{lem3.9} preserves $K$, so all
ports remain passive by Lemma~\ref{lem8.1}. For any $C\in K$,
Lemma~\ref{lem3.5} still gives a fork at $C$. A proper path of
three saturated vertices in $F$ retains its matches in $E_C$,
so its ends are mates by Lemma~\ref{lem3.4}(3), hence mates
in $F$. Finally, Lemma~\ref{lem8.2} and preservation of the cost in $F$
exclude (a). We may therefore use the last assertion of
Lemma~\ref{lem3.6}, in particular $i\le2$ in (c).
We work with the signing after the possible rephasing.

Call a center \emph{incident with} a port if one of its arms
meets that port. Consider a flip as in (b), of old sum $b$.
For $b=-1$ the flip alone raises the charge from $-2$ to zero.
Any flipped ports were negative, so their matching seams become
proper. Their twins, the only other possible port recipients,
were physically free.

For $b=0,1$ suppose a center $C$ is incident with all flipped
ports (take any $C$ if there are none). We even allow one extra
positive port as a recipient missed by $C$, since its seams stay proper.
The star at $C$ had charge $-2$, so the change in $F$ leaves
its exterior $E_C$ with charge $-2b$. Give the star charge
$2b$ as follows.
\begin{itemize}
\item For $b=1$ reverse the star. Any flipped ports were positive.
\item For $b=0$ there is just one flipped port of old sign $s$,
at an arm $A$ of $C$. Give $C,A$ sign $s$ and the other arms
sign $-s$. The only internal equality is $CA$.
\end{itemize}
In either case an arm of $C$ incident with a flipped port
takes the old sign of that port. Its seam to the flipped port
is proper, as is its other seam, since the two pins originally
had opposite signs and at most one of them flipped. This also
protects any receiving twin. We must check edges of $E_C$ outside
$F$. Only a flipped repeated port $p$ can change such an edge.
By Lemma~\ref{lem4.2}, the two arms at $p$ are mates, one at
$C$ and the other in $E_C$. The first turns positive, releasing
the second to receive $p$. The port $p$ stays free in $F$ by
Lemma~\ref{lem3.6}, since it has degree one there. Both recipients
belong to the same changed row of the fork. In every unchanged
row the two pins retain opposite signs and remain free in $E_C$,
so the row contributes exactly one seam match. This gives a
balanced sink.

Two positive ports flipped in (b) or adjacent to $u$ in (c)
must therefore be incident with the same set of centers.
Otherwise use the alternative one-contact
flip of Lemma~\ref{lem3.6} at a port incident with a center missed
by the other: this is exactly the extra recipient allowed above.
This disposes of (b), since any two flipped ports have the same
sign and in the positive case now have a common center.

In (c), if the $i$ ports at $u$ are negative, $u$ is already
a good positive center linked to $K$: each such port has a
matching seam and a physically free positive spare by passivity;
each remaining neighbor has a free nonport far tip. This is
impossible. Hence $u$ is negative and the ports are positive.

Write $p_1,\ldots,p_i$ for the ports at $u$. If $i=1$ and a
center misses $p_1$, flip $u$ and its two saturated neighbors,
of sum one. The latter are not mates; they lose their matches
and receive distinct free nonport far tips by square-freeness.
The only port receiving an equality is $p_1$, which receives
$u$. This is the case $b=1$ with no port flipped and one extra
recipient above.

Take a common incident center $C$ and mark its arms $A_j$ at
$p_j$. These are distinct private arms, since each already has
its center, its positive tip and its mate. If $i=1$, every center meets $p_1$.
Since $x\ge2$, Lemma~\ref{lem4.2} forces $p_1$ to be repeated at
$C,D$ and $x=2$. If $i=2$, the two sets of incident centers
coincide, so the ports are either both single or both repeated
at the same two centers $C,D$. We choose a second center $E$ and a link from
an arm $k$ of $C$ to an arm $r$ of $E$, meaning $k=r$ or $kr$
is a match.

\begin{itemize}
\item For single ports choose among all links at $C$ in $K$,
giving priority first to a shared arm, then to a match at a
marked arm, finally to a match at the unmarked arm. A link
exists since $K$ is connected and $x\ge2$.
\item For repeated ports, let $B_j$ be the arms at $D$ meeting
$p_j$. They form triangles $A_jB_jp_j$ by Lemma~\ref{lem4.2}.
An additional shared arm or match between the two stars is
possible only for $i=1$, and then there is at most one: a shared
arm with two matches violates (i), and three matches violate
(ii) with $p_1$. For the latter application, $A_2$ is private
if $i=2$; if $i=1$, all arms would be private since $x=2$ and
three matches leave no shared arm. If there is an additional
link, use it with $E=D$.

Otherwise apply Lemma~\ref{lem4.1} to $C,D,u$ with these $i$
triangles. The remaining neighbors at $u$ are saturated nonmates
with physically free far tips; the remaining arms are distinct
and no two are mated. Thus two of their positive tips must
coincide. They are on different stars by square-freeness, and
their common tip is not a port by Lemma~\ref{lem4.2}. It is
therefore a third center $E$, forcing $i=2$. The remaining arms
of $C,D$ are distinct arms of $E$. Take the one shared by
$C,E$ as $k=r$.
\end{itemize}

We now make one change for all these links. Flip $u$ and its
$3-i$ saturated neighbors. Flip $E$ and its two arms other
than $r$. Complete the change at $C$ as follows, so a shared
linking arm is flipped only once.
\begin{itemize}
\item If $k$ is unmarked, flip $C$ and all its unmarked arms,
including $k$. Also flip each pair $A_j,p_j$ together, omitting
a pair exactly when $p_j$ is single and $A_j$ is mated to an arm
of $E$. By priority an omission is possible only for a shared
link. Two omissions would give two matches between the stars
in addition to the shared arm, contrary to (i) since the marked
arms are private.
\item If $k$ is marked, the stars are disjoint and both ports
are single. At $C$ flip only the pair $A_j,p_j$ with $A_j=k$,
leaving $C$ and its other two arms unchanged.
\end{itemize}
These groups of flipped vertices are disjoint. Indeed, $u$ and
its saturated neighbors are nonports in $F$, and two centers
share at most one arm. If $C$ and $E$ share an arm it was chosen
as $k=r$, so it is counted only at $C$.
The group at $u$ has old sum $2-i$. The group at $C$ before
the pairs has sum $i-2$ (it is empty for a marked link, when
$i=2$). Each pair has sum zero and the group at $E$ has sum
$-1$. Thus the total old sum is $-1$ and the charge rises
from $-2$ to zero.

We check the matches. At most one pair $A_j,p_j$ is left
unchanged. If this occurs, its single port receives $u$, giving
the only equality at $u$. Every flipped single port receives
its negative spare, a free nonport or a twin released by the flip
of $A_j$. The saturated neighbors of $u$ lose their matches and
receive their free negative nonport far tips. All these spares
and far tips are distinct by square-freeness at $u$.

For repeated ports, first suppose $E=D$. Here $i=1$ and the
chosen link misses $A_1,B_1$, so both turn positive and retain
their match, while $p_1$ is negative and free. If $E\ne D$,
the unchanged arms
$B_1,B_2$ of $D$ lose their mates $A_1,A_2$ and receive
$p_1,p_2$, respectively. The third arm of $D$ is an arm of
$E$ distinct from $r$, so it flips with $E$. It is therefore
the only arm that agrees with $D$.

If $C$ flips, its only possible equality is with the arm
of an omitted pair, which loses its mate at $E$. If $C$ stays
positive, it receives only $k$. If $k=r$, all three arms of
$E$ flip with $E$ and all three edges stay proper. Otherwise
$r$ stays negative and $Er$ replaces $kr$.

By Lemma~\ref{lem3.5}, two flipped arms can remain mated only
across the two stars. For single ports, if $k$ is marked, it
is the only flipped arm at $C$ and its mate $r$ does not flip.
If $k$ is unmarked, it is the only unmarked arm at $C$, and
we omitted every marked arm mated to an arm of $E$. For repeated
ports with $E=D$, the chosen link is the only one besides
$A_1B_1$, so only $A_1B_1$ is retained. For $E\ne D$, each
$A_j$ loses its mate $B_j$ and $k$ is itself an arm of $E$.

It remains to check the newly positive arms whose old tips,
taken relative to $C$ or $E$, stay positive. Neither a marked
linking arm nor either end of the retained match is among them,
since their ports flip. Each such arm has lost its mate and its
center has flipped, so it receives only its old tip. Their tips are free
and distinct within each star. A flipped arm at $C$ receiving
its old tip must be unmarked and private: a marked arm's port
would flip too, and a shared arm would be the chosen link
$k=r$ (by the choice of link and uniqueness of the unmarked
arm if $i=2$, or since $x=2$ if $i=1$). Both its owners
would therefore flip. A common tip across stars would be a port,
forcing the arms to be mates by Lemma~\ref{lem4.2}, a case
already excluded for these arms. None of these tips is an
unchanged $p_j$, which would be single with its only seam at
$A_j$. Nor can a tip receiving an equality be $C$ when $C$
stays positive, since then the stars are disjoint. The spares
and far tips used at $u$ were negative, so are distinct from
all these positive tips. Thus all the new equalities form a
matching.

All cases give a contradiction. Recall that a
balanced admissible raw signing on $X$ restricts to a balanced
admissible signing of $G$ cutting all its pendant edges. Together
with the sufficiency proved in Section~2, this completes the proof.
\qed

\section{Removing squares and reducing the end blocks}

In Sections~9--12 we allow parallel edges but no loops. Two parallel
edges form a cycle of length two. A maximal set of two or three parallel
edges is called a \emph{double edge} or a \emph{triple edge}, respectively.
Degrees count multiplicity, including the \emph{monochromatic degree},
the number of incident equalities. Admissibility still requires
the equalities to form a matching, so parallel edges must be proper.
A $2$-bisection is a balanced admissible signing.

The case without leaves in our induction is the following theorem
of Liu. It also follows from Frijio~\cite{Fr26}
by Petersen's theorem.

\begin{theo}{\rm(Liu~\cite[Lemma~8.6]{Li26})}\label{theo9.1}
Every connected bridgeless loopless cubic multigraph other than
the Petersen graph admits a $2$-bisection.
\end{theo}

We prove Theorems~\ref{theo9.1} and~\ref{theo9.3} and
Lemma~\ref{lem9.4} by simultaneous induction without computer
assistance. The two reductions below preserve the degrees
of surviving vertices and \emph{lift} admissible signings by
signing the deleted vertices with charge zero, without increasing
any surviving monochromatic degree. In particular a free vertex
stays free, so any leaf whose edge was cut still has its edge cut.

In a connected subcubic multigraph, consider a double edge or
an induced \emph{diamond} ($K_4$ minus an edge). Its two vertices
of internal degree two are its \emph{terminals}. Suppose each has
an edge to the outside, called an \emph{attachment}. For distinct
outside ends $x,y$ the \emph{two-terminal reduction} replaces the
piece and its attachments by an edge $e=xy$, giving a connected
graph $J$. We distinguish new edges from any parallel copies.
A cycle using one attachment uses both; replace its passage through
the piece by $e$, or conversely expand $e$ along a path through it.
Thus $e$ is a bridge exactly when both attachments are, and all
surviving edges retain their bridge status. Corresponding bridges
induce the same partitions of the surviving vertices.

Start with an admissible signing of $J-e$. For a double edge use
opposite signs on its terminals. Make both attachments proper if
$x,y$ disagree; if they agree, put the unique new equality at a
free end of $e$, provided one exists. For a diamond always make
both attachments proper. If the terminals agree give both other
vertices the opposite sign; otherwise give the other two vertices
opposite signs to one another. The internal equalities then form
a matching of size one or two, respectively. Both extensions have
charge zero on the piece. In particular every admissible signing
of $J$ lifts as claimed, since deleting an equality frees both ends.

For squares we use Liu's smoothing operation~\cite{Li26}, counting
contacts by incidence.

\begin{lem}\label{lem9.2}
Let $H$ be a connected loopless subcubic multigraph and
$S=s_0s_1s_2s_3s_0$ an induced square whose vertices all have degree
three. Let $a_i$ be the neighbor of $s_i$ outside $S$. The edge
$s_ia_i$ is an \emph{attachment}, and its incidence at $a_i$ is
the \emph{contact} at position $s_i$. Two contacts \emph{coincide} if
their outside vertices are the same.
A \emph{smoothing} deletes $S$ and joins the contacts
in pairs according to $01\mid23$ or $03\mid12$; for instance,
the first pairing adds $a_0a_1$ and $a_2a_3$.

If each component of $H-S$ has at least two contacts, some
smoothing is connected and loopless and has exactly the bridges
of $H$, with the same partitions of the surviving vertices.
In particular, if $H$ is bridgeless, some smoothing is connected,
bridgeless and loopless.

Regardless of the distribution of the contacts, an admissible
signing of either loopless smoothing lifts to one of $H$ with two
vertices of each sign on $S$ and no increase in the monochromatic
degree of any vertex outside $S$.
\end{lem}

\pf
If the four outside signs are balanced, give each square vertex
the sign opposite to its outside neighbor. No vertex on a balanced
square has two like neighbors there. Otherwise at most one new
edge is proper. Alternate on $S$, cutting both attachments of the
proper pair if present, possible since the positions are consecutive.
Each equal pair contributes exactly one monochromatic attachment,
at one end of the deleted equality. Thus each outside vertex gains
at most as many equalities as it loses, even if two contacts
coincide. Each square vertex has two proper square edges in this
case, which proves the lifting assertion.

Assume each component has at least two contacts, as holds if $H$
is bridgeless since a lone attachment would be a bridge. Now no
attachment is a bridge. A bridge within a component of $H-S$ is a
bridge of $H$ exactly when one side has no contact, and then keeps
the same sides on the surviving vertices in any connected smoothing.

If there are two components, each has two contacts. At most one
pairing is internal to the components. Joining across twice puts
both new edges on a cycle and bypasses every bridge separating
the contacts of either component.

If $H-S$ is connected, every new nonloop edge lies on a cycle.
A bridge separating contacts survives only if it splits them two
against two and we pair within each side. All such splits agree:
the cuts of two bridges have a pair of disjoint sides, whereas
two distinct partitions of four positions into pairs have all four
intersections nonempty.
A vertex with two contacts has exactly one edge left in $H-S$
by connectivity and the degree bound. That edge is a bridge
separating its two contacts from the other two. Hence a pairing
creating a loop is already excluded by the same split. Three
contacts at one vertex would isolate it from the fourth. At most
one of the two smoothings is therefore forbidden.
\qed

\bigskip

Replacing each end block of a connected cubic graph with bridges
by a leaf gives a graph with degrees one and three satisfying
\begin{align}
 \text{There is a leaf on each side of every bridge.}\label{eqn4}
\end{align}
Indeed each side of a bridge tree edge contains a leaf of the tree.
A solution with a specified leaf \emph{soft} is a balanced admissible
signing cutting every other pendant edge. We retain \emph{bad} for
the absence of a solution with all pendant edges cut.

\begin{theo}\label{theo9.3}
Let $G$ be a connected loopless multigraph with all degrees in
$\{1,3\}$, satisfying \eqref{eqn4} and having $k\ge2$ leaves.
\begin{itemize}
\item[(1)] Allowing any one specified leaf to be soft always gives a solution.
\item[(2)] If $G$ is bad, then $k\in\{3,6\}$.
\end{itemize}
\end{theo}

\begin{lem}\label{lem9.4}
A connected loopless multigraph with all degrees in $\{1,3\}$ and
exactly one leaf has a solution if its bridge tree is a path.
In particular this holds when its only bridge is the pendant edge.
\end{lem}

To \emph{complete} a side of a bridge attach a new leaf at the
endpoint on that side, called its \emph{root}. This preserves
\eqref{eqn4} whenever it holds, since the new leaf replaces a
side containing a leaf. Solutions of both completions combine:
give the roots opposite signs by reversal if necessary, remove
the two new leaves whose signs also cancel, and restore the bridge.

\bigskip

\noindent\textit{Proof of Theorems~\ref{theo9.1} and~\ref{theo9.3} and Lemma~\ref{lem9.4}.}
We induct simultaneously on $|G|$, writing $k$ for the number of
leaves. For $k=0$ we assume $G$ bridgeless and not the Petersen
graph, for $k=1$ that its bridge tree is a path, and for $k\ge2$
that \eqref{eqn4} holds. For $G=K_2$ opposite signs give a
solution. A solution with every pendant edge cut also serves
for any choice of a soft leaf.

If $k=1$ and there is a nonpendant bridge, complete both sides.
Each has at least two vertices before completion, so both resulting
graphs are smaller. Their bridge trees are paths, obtained by
extending each cut end by one edge. One completion has a single
leaf and the other has two leaves at the ends of its path, so
satisfies \eqref{eqn4}. The first has a solution by the
induction hypothesis for Lemma~\ref{lem9.4}, and the second by
that for Theorem~\ref{theo9.3}(2), since $2\notin\{3,6\}$.
The two solutions combine as above. Thus for $k=1$ we may assume the only bridge
is pendant.

A triple edge or $K_4$ exhausts $G$, and any bisection works.
In the simple square-free case Theorem~\ref{theo2.2} gives a
solution except for the five templates with leaves. They have
three or six leaves. For any specified leaf, Proposition~\ref{prop2.3}
gives a signing of charge two with that leaf positive and its
neighbor free. Flipping just the leaf gives the required solution
with this leaf soft.

We now reduce $G$ to a connected loopless graph $J$ with the
same leaves, preserving the bridge hypothesis for its value of $k$.
First use the two-terminal reduction for a double edge or diamond.
If the outside ends coincide at $x$, the third edge at $x$ is a
bridge with a leafless side. Thus $k=1$ and this edge is pendant.
Put $x$ opposite the leaf and sign the piece as above: the diamond
has two proper attachments and the double edge gives one equality
at $x$. Otherwise the reduction works by the bridge correspondence;
for $k=1$ both attachments lie on a cycle since at least one is
nonpendant.

In the absence of either piece, $G$ is simple with an induced
square $S$. If every component of $G-S$ has at least two contacts,
use Lemma~\ref{lem9.2}. Otherwise each one-contact component is
a side of a bridge.

If there are four components, all four attachments are bridges,
so $k\ge2$ and \eqref{eqn4} holds. Alternate on $S$. At each
square vertex of sign $s$
complete the corresponding component with a new leaf and apply
Theorem~\ref{theo9.3}(1) inductively with this leaf soft. Indeed
the component contains an original leaf; for a single vertex just
use the ordinary solution of $K_2$. Give the new leaf sign $s$ by
reversal and replace it by the square vertex. This is admissible
since the vertex was free on $S$, and the component contributes
$-s$. Thus we have a solution cutting all pendant edges.

It remains to obtain $J$ when the contact counts are $3+1$ or
$2+1+1$. For $k\ge2$, choose a leaf in each component in the
first case and in each one-contact component in the second.
These leaves exist by \eqref{eqn4}. In the $3+1$ case the side
opposite the one-contact component consists of the square and
the three-contact component, and no square vertex is a leaf.
For $k=1$ only $3+1$ is possible: the one-contact component is
the leaf. Choose this leaf and a new vertex subdividing an edge
inside the other component. Such an edge exists since a single
vertex carrying the three contacts would give a diamond with
three consecutive square vertices.

Join the chosen vertices by a temporary edge $g=xy$. The augmented
graph is subcubic. Joining the two components in question combines
their contacts, so each component outside $S$ now has at least two.
Apply Lemma~\ref{lem9.2} and then delete $g$. The edge $g$ lies on
a cycle before smoothing and hence also afterwards, so its deletion
leaves a connected graph.

A bridge already present just after smoothing has the same split
of the surviving vertices as in the augmented graph. For $k\ge2$
it was also a bridge of $G$, since adding $g$ cannot create a bridge.
Its two sides therefore contain original leaves, which are again
leaves after deleting $g$. For $k=1$ the augmented graph has no
bridge, since the subdivided edge was on a cycle and $g$ bypasses
the pendant edge. Finally, every bridge first exposed by deleting
$g$ separates $x$ from $y$, since otherwise adding $g$ back
would leave it a bridge. This proves~\eqref{eqn4} for $k\ge2$.

For $k=1$ every bridge consequently lies on the path between the
blocks containing $x$ and $y$ in the bridge tree. The subdivision
vertex has two distinct neighbors outside $S$ and was incident
with no attachment. Suppressing it restores the original edge
without creating a loop. Its two incident edges either lie on a
common cycle or merge into one bridge, so the bridge tree remains
a path. In both cases the resulting $J$ is precisely the smoothing
of $G$ with the chosen pairing.

Both reductions lift solutions, also with any specified soft leaf:
the original leaves survive and no surviving vertex gains in
monochromatic degree. Each reduction deletes at least two vertices.
Thus for $k\ge2$ induction gives (1) and (2), since badness passes
to $J$. It also gives the required solution for $k=1$ and for $k=0$
unless $J$ is the Petersen graph.

It remains to treat $k=0$ when $J$ is the Petersen graph.
For a new edge $uv$,
use the two-element subsets of $[5]$ as in Section~1. Choose
$t\in u$ and give positive signs to the four sets containing $t$
and to $v$, negative signs to the other five. This is balanced
and admissible in $J-uv$: the four sets are independent, and of
the two formerly adjacent to $v$ only the one other than $u$
remains adjacent. A negative vertex has at most one negative
neighbor, its complement in $[5]\setminus\{t\}$. Thus $u$ is
free, which suffices for the two-terminal reduction.

For a smoothing, number $S$ so the new edges are $a_0a_1,a_2a_3$
with $a_2\notin\{a_0,a_1\}$. Indeed, the two new edges of
the simple graph $J$ share at most one end, and reversing the
cyclic order if necessary puts an unshared end of the second
edge at position $2$. Use $u=a_0$, $v=a_1$ and
$t\in a_0\setminus a_2$, and delete $a_2a_3$ as well. The first
three outside signs are $+,+,-$. If the fourth is negative,
make all attachments proper as in Lemma~\ref{lem9.2}. If positive,
give the square signs $+,-,+,-$ in order. Only the attachment
at the free vertex $u$ is monochromatic, even if $a_3$ coincides
with $a_0$ or $a_1$. This completes the induction.
\qed

\section{The end blocks}

A \emph{shore} is a connected bridgeless loopless multigraph with one
vertex $r$ of degree two, called its root, and all other vertices of
degree three. Each end block of a connected cubic graph with a
bridge is a shore, rooted at the end of its unique incident bridge.

Liu~\cite{Li26} asked whether every simple shore admits an
admissible signing balanced off the root, that is, with equally
many positive and negative vertices other than $r$. For any
shore $H$ we may attach a leaf to $r$ and apply Lemma~\ref{lem9.4}.
The added pendant edge is the only bridge. Its ends have opposite
signs, so the signs on $H-r$ sum to zero. Deleting just the leaf
gives the desired signing of $H$. For simple shores this also
follows from Frijio~\cite{Fr26}, since $H-r$ has a
perfect matching by Liu~\cite[Section~8.5]{Li26}.

A signing of a shore is \emph{good} if it is admissible,
$r$ is positive, and either $Q=-1$, or $Q=1$ and $r$ is free.
In particular, no condition on the freeness of $r$ is imposed when
$Q=-1$. A shore is \emph{rigid} if it has no good signing.

Suppose a solution with one leaf soft gives positive signs to
that leaf and its neighbor.
A good signing of charge one replaces the leaf by the shore with
a free positive root. For charge $-1$ reverse the signing first,
so the new edge is proper. Either way the charge and admissibility
are preserved.

Recall that $L_h$ is obtained by adding $h$ layers to $L_0$,
the graph $K_{3,3}$ with one edge subdivided by $r$. For the
induction let $D_0$ be a triangle with the edge opposite $r$
doubled, and obtain $D_h$ by the same layer operation.

\begin{theo}\label{theo10.1}
The rigid shores are precisely
$L_h,D_h$, $h\ge0$. In particular, the simple rigid shores are
precisely the graphs $L_h$.
\end{theo}

\pf
In $L_0-r$ every admissible signing is balanced with the two
neighbors of $r$ opposite, as proved in Section~2. The double
edge gives the same conclusion for $D_0-r$. To see that this
property persists when we add a layer, restrict an admissible
signing off the new root to the old graph minus its root. The two
old neighbors of the root have opposite signs by induction. If
the new pair agreed, one vertex would agree with both its partner
and its preceding neighbor. Hence the new pair is opposite and
contributes zero. In either family, on restoring the root,
the charge equals the root sign and the root has a like neighbor,
forcing any further edge at the root to be proper. This proves
rigidity. We also have a proper balanced signing off the root:
extend the bipartition of the base minus its root by giving each
new pair signs opposite to its respective preceding neighbors.

Conversely let $H$ be a rigid shore. We induct on $|H|$. Its root
neighbors $u,v$ are distinct since otherwise the third edge at their
common neighbor is a bridge. If $uv$ is double we have $D_0$.
If $uv$ is single, let $a,b$ be the remaining neighbors of $u,v$,
respectively. They are distinct by the same bridge argument.
Remove this layer by replacing the triangle and its attachments by
the path $arb$. This gives a shore since cycles using the attachments
use both and survive the replacement.

The smaller shore is rigid. Otherwise take a good signing. If $r$ is
free, $a,b$ are negative. Reverse all signs except that of $r$ and
insert $u,v$ negative. The new charge is the negative of the old
one, $r$ stays free and the only new equality is $uv$. Otherwise
the charge is $-1$ and $a,b$ are opposite. Put $u,v$ opposite to
$a,b$, respectively: the charge stays $-1$ and the only new equality
is at $r$. Both contradict rigidity. Induction now gives the result
by adding back the layer.

Henceforth the root neighbors are nonadjacent. We use the
two-terminal reduction of Section~9 or smooth an induced square
missing $r$, giving priority to any piece with an attachment at
$r$. Since $H$ is bridgeless, Lemma~\ref{lem9.2} applies to
every such square. A double edge cannot
contain $r$, since its neighbors are distinct. In a diamond $r$
would have to be a terminal, with adjacent neighbors. If the
outside ends of a double edge or diamond coincide, their common vertex must be $r$ by bridgelessness.
A double edge would give $D_0$; for a diamond sign the terminals
negatively and all other vertices positively, giving a free root
and charge one.

In all other cases a reduction, when available, gives a smaller
shore $J$. Indeed, it preserves bridgelessness and the degree
of each surviving vertex, including $r$.
A good signing would lift since the charge and root sign are
preserved and a free root stays free.
Hence $J=L_h$ or $D_h$ by induction. Denote the root neighbors
in $J$ by $u,v$ and call the incidences of the new edge or edges
\emph{contacts}. Start with $r$ positive and $J-r$ properly signed
as above with $u$ positive and $v$ negative. Delete the new edges;
call the remaining edges old. We restore the piece with charge zero,
using the two-terminal rule or alternating on the square, unless
all square attachments are made proper as in Lemma~\ref{lem9.2}.

If a new edge meets $r$, name it $ru$ before signing.
All old edges are proper, since the only equality before the
deletion was $ru$. For a double edge put the equality
at $u$, and for a diamond make both attachments proper. For a
square alternate, taking the position at $r$ negative. If $r$
has two positions, they are opposite by nonadjacency of its
neighbors, so both attachments there are proper. Apart from $r$
only $u$ can have two contacts, and all outside vertices are free
on the old edges. This gives a free root and charge one unless the
second edge is $uc$ and both positions at $u$ are positive.
Let $d$ be the remaining old neighbor of $u$. If $d\ne c$, then
$d$ has no contact, since $ru$ is the only edge between $r$ and
$u$ in $J$. Flip $u$. The charge becomes $-1$, both attachments
at $u$ are proper and the new equality $ud$ is allowed since
$d$ was free. If $d=c$, only $J=D_0$ has a double edge at $u$, so $c=v$.
The cyclic contacts are $r,u,v,u$. Then $H-r$ is $K_{3,3}$ minus
the edge from $v$ to the position at $r$, with one class consisting
of $u$ and the positions at $r,v$. Hence $H=L_0$.

Now the new edges miss $r$, so $u,v$ are also its neighbors in
$H$. An induced square in $H-r$ through either vertex would
have an attachment at $r$ and would therefore have taken priority.
Thus no such square exists. We claim that both $u$ and $v$
have contacts, with just one possible exception.
Indeed if $uv$ is present in $J$ it must be new. Otherwise
$J=L_0$, with classes $\{u,w,w'\}$ and $\{v,z,z'\}$ off the
root. Each square of $J-r$ through $u$ or $v$ must use a new edge,
since otherwise it survives as an induced square of $H-r$
with an attachment at $r$. Suppose one root neighbor, say $u$,
has no contact. The two
squares $uzwz'u$ and $uzw'z'u$ require a new edge each,
one at $w$ and one at $w'$, both going to $\{z,z'\}$.
These exhaust the new edges, so $v$ has no contact either.
The analogous two squares through $v$ force these edges to
meet different vertices of $\{z,z'\}$. In this exceptional case write them as
$wz,w'z'$. Put $w,z$ positive and $u,v,w',z'$ negative. The only
old equalities are $uz'$ and $vw'$, the charge is $-1$ and the
outside signs balance, so make all attachments proper.

When both have contacts, name the ends before signing so $u$ has
at least as many as $v$. Flip $u$ to negative. The charge is $-1$
and $r$ is free. If $u$ has two contacts, all old edges are proper.
Any repeated contact vertex is $u$ or $v$, and its two positions
are consecutive: opposite positions, the repeated vertex and
either intervening position would form an induced square in
$H-r$ through a root neighbor, contrary to priority. Alternation
therefore gives each repeated vertex just one equality.

Otherwise each has one contact. All contacts are at distinct
vertices: if one new edge is $uv$, the other misses both ends;
otherwise a repetition requires a common neighbor of $u,v$ in the
bipartite graph $J-r$, where they are in opposite classes.
The only old equality is $ua$, where $a$ is the remaining neighbor
of $u$ off the root. If $a$ has no contact, make the attachment
at $u$ proper; the other outside vertices are free. If $a$ does have
a contact, we are restoring a square. Flip $a$ as well.
Now $ua$ is proper again, and the only possible old edge with
equal ends is the remaining edge at $a$ other than $ua$. The
charge returns to one and $r$ remains free, since $a$ is neither
$u$ nor $v$. Both new edges were proper before either flip.
Each of $u,a$ occurs once among the contacts, and their original
signs were opposite, so the four contact signs still balance.
Thus all attachments can be proper.

Finally, in the absence of reductions $H$ is simple and every
square contains $r$: a chord would give a diamond or a cubic
component. Write $u,v$ for the neighbors of $r$ in $H$.
If $rutvr$ is a square, take an admissible signing of $H$ balanced
off $r$, as above, and delete $r$. If $u,v$ agree, take both
negative and restore $r$ positive, giving charge one and a free
root. Otherwise $t$ agrees with one of them, say $u$, taken
positive. Since $ut$ was already monochromatic, $r$ had to agree
with $v$, which is now free in $H-r$.

Starting at $u$, follow its proper edge, stopping before a free
vertex or one whose mate has already been visited. At each vertex
entered after $u$ continue by the other proper edge: each is cubic
since $v$ is free. Proper edges between saturated vertices have maximum
degree two and degree at most one at $u$, so the walk cannot
repeat. The stopping rule keeps every mate outside the visited
list, and every proper edge at a visited vertex is used by the
walk. Thus flipping the list removes all its old matches and creates
just one equality, on the final edge of the walk, whose
unvisited end is free or has just lost its mate. The list alternates
from $+$, hence has sum zero or one. As $u$ was flipped and the free vertex $v$ was not,
restoring $r$ positive gives charge $1$ or $-1$ with both
neighbors negative.

If $H$ is square-free, attach a cherry to $r$. This simple
square-free graph has exactly two leaves, whereas the exceptions
in Theorem~\ref{theo2.2} have zero, three or six. It therefore
has a solution. Take the cherry root positive, so the
cherry contributes $-1$ and $H$ contributes one. If $r$ is positive
it is free in $H$; otherwise reverse $H$ to obtain charge $-1$
with $r$ positive. This completes the induction.
\qed

\begin{obs}\label{obs10.2}
Let $H$ be a connected graph in which each vertex has degree one
or three. Obtain $H^+$ by replacing each leaf $v$ by $L_{h_v}$,
where the integers $h_v\geq0$ may be chosen independently.
For $H=K_2$ join the two roots. Then the following hold.
\begin{itemize}
\item[(1)] The charges of the admissible signings of $H^+$ are precisely
those of the admissible signings of $H$ cutting all pendant edges.
\item[(2)] $H^+$ and $H$ have the same deficiency.
\end{itemize}
\end{obs}

\pf
By the proof of Theorem~\ref{theo10.1}, each inserted block has
charge equal to its root sign and forces its attachment edge to
be cut. Replace each block by a leaf of the root sign. Conversely,
give each root the sign of the deleted leaf and use the proper
balanced signing off the root constructed above. Its two neighbors
in the block are opposite, so the signing is admissible and the
charge is unchanged.

Put $q_v=(|L_{h_v}|-1)/2$. At most $q_v$ edges of a matching
can lie inside this block, and the remaining edges, after all
blocks are contracted to leaves, form a matching of $H$.
Conversely, every matching of $H$ extends by $q_v$ edges per
block: in $K_{3,3}-ab$ match $a$ and $b$ to other vertices, then
match the two remaining vertices to each other. Use the edge within
each added layer, leaving the root available for the attachment.
Thus $\nu(H^+)=\nu(H)+\sum_v q_v$,
while $|H^+|=|H|+2\sum_v q_v$.
\qed

\section{The three-leaf case}

We use the arm signings of Section~2. Order each arm from the
poles to its hub, calling the ends of a junction edge the
\emph{inner} and \emph{outer} end in this order. We call junction
edges and edges within units \emph{arm edges}; this excludes the
pendant edge at the hub.

\begin{theo}\label{theo11.1}
Let $G$ be a connected loopless multigraph satisfying \eqref{eqn4}
with all degrees in $\{1,3\}$ and exactly three leaves.
Then $G$ is bad if and only if it is the claw or a two-pole template.
\end{theo}

\pf
Sufficiency follows from Proposition~\ref{prop2.3}. We first
record two signings of a two-pole template $J$.

For the first, fix an arm $i$ and give both poles positive
majority, with all triangle minorities at $i$. Start arm $i$ positively and both
others negatively, continuing properly. Only singletons can give
initial equalities, all on arm $i$, at distinct vertices if
there is a unit. Thus this works unless both poles are singletons
and arm $i$ is empty. The charge is two, and the two hubs off
$i$ are negative and free.

Second, for every edge $e$ we sign $J-e$ admissibly with charge
zero, cutting all surviving leaf edges. The ends of $e$ agree, and the
construction designates one of them as a free nonleaf. Leaf status refers
to $J$, freeness to the remaining edges; isolated vertices count
towards the charge.

\begin{itemize}
\item For a pendant edge on arm $i$ take the signing of charge
two in Proposition~\ref{prop2.3}: positive majorities, triangle
minorities at distinct indices off $i$, all first signs negative.
Change the detached leaf to negative. Its hub is free.

\item For an edge joining corners $i,j$ give both sign $+$ and
the third sign $-$. Give the other pole negative majority with
minority at $i$ if triangular. Start arm $i$ negatively and the
others positively; continue properly. Corner $i$ is free. The
only initial equalities are at $j$ in the broken triangle and
at the other pole on arm $i$ if it is a singleton.

\item For an arm edge on arm $i$ give the poles opposite majorities.
Start the other two arms with opposite signs in either order and
continue properly. Put each triangle minority on the arm starting
with that pole's majority sign. Thus only singletons give initial
equalities there, one each on different arms.

On arm $i$ each track starts with its pole's majority sign.
Up to the junction or unit containing $e$, put these signs on
the right of each preceding unit and their opposites on the left,
in track order. Each pair thus has one vertex of each sign, so
each vertex has exactly one like neighbor in its unit and all
entering edges are proper. For a junction edge $e$ take the next pair
or hub of the sign of its inner end and continue properly.
The other junction edge is proper and the outer end is free.

For $e=uv$ within a unit, $u$ on the left, sign its left pair
as before. Give $v$ the sign $s$ of $u$ and its partner $-s$.
The only equality in this unit joins the two vertices of sign $-s$.
Start
the next pair or hub with $s$ and continue properly. Thus $u$
is free, and the only equality from this junction onwards is the
edge leaving $v$. It misses the internal equality.
\end{itemize}
In the last two constructions the poles cancel, every unit is
balanced and each hub cancels its leaf.

Now let $G$ be bad and proceed by induction on $|G|$. The simple
square-free case follows from Theorem~\ref{theo2.2}.
Reduce a double edge or diamond, if present, to an edge $e$ as in
Section~9. The outside ends are distinct, since otherwise the
third edge at their common end would cut off a leafless side,
contrary to~\eqref{eqn4}. The reduction preserves~\eqref{eqn4}
and the three leaves. A solution would lift, so the smaller graph
is bad and hence a template $J$ by induction. Use the signing of
$J-e$ above if $J$ has two poles. For a claw give both ends of $e$ sign $+$ and
the other two leaves sign $-$, leaving the center free in $J-e$.
The two-terminal rule restores the piece with charge zero,
placing any necessary monochromatic attachment at the free
nonleaf. This gives a solution.

Thus $G$ has a square $S$, necessarily induced. Choose one
containing a neighbor of a leaf if possible. Four components
outside $S$ would require four leaves by \eqref{eqn4}. The joint
induction in Section~9 gives a connected loopless smoothing $J$
satisfying \eqref{eqn4}, bad by Lemma~\ref{lem9.2}, hence a template
by induction. Write $e,f$ for the new edges. We must replace them
by $S$ and its four attachments. For each new edge, the positions
of its two ends on $S$ are consecutive. We count contact signs by
incidence, even when two ends coincide.

First suppose $e,f$ meet at a hub $x$ or at the center $x$ of
a claw. If the positions at $x$ are opposite, $S$ together with
$x$ replaces $x$ by a $K_{2,3}$, with the three old edges attached
one each to its three vertices of degree two. At a hub, take the
degree-two vertex carrying the pendant edge as the new hub.
The other two degree-two vertices and the two degree-three
vertices induce the new last unit. For a claw all three attachments
are pendant, giving singleton poles and three empty arms. In each
case $G$ is a two-pole template, as required.

If instead the positions at $x$ are consecutive, alternate on $S$.
For the claw give the center either sign and
cut all leaf edges: the leaves at $S$ cancel and the center
sees opposite signs there. For a hub take $e$ in its last
junction. The signing of $J-e$ leaves $x$ free.
The other end of $e$ agrees with $x$ but that of $f$ opposes
it, so these two ends are opposite. Delete $f$ and alternate
to cut both their attachments; $x$ receives one equality.

Henceforth $J$ is a two-pole template. We seek a balanced
admissible signing of $J-\{e,f\}$ cutting the surviving pendant
edges. If the contact signs balance, cut all four attachments as
in Lemma~\ref{lem9.2}. Alternatively, we may alternate on $S$ if
the monochromatic attachments meet distinct free nonleaves
outside $S$. In the signing of $J-e$, the ends of $e$ agree.
Since their positions are consecutive, we can alternate so that
of these two attachments only the one at the designated free
end is monochromatic.
This works whenever both ends of $f$ are free nonleaves after
deletion and neither is the designated end of $e$. One may
coincide with the other end of $e$, whose attachment for $e$
is proper.

\medskip

\noindent{\it A pendant edge $e$ on arm $i$.}
For an arm edge $f$ on arm $j$, use the pendant signing for $e$.
Beyond the first unit both ends of $f$ are free, since every
possible equality outside the poles is in an initial junction.
Only the first unit and the initial junction require care.

If $f$ lies in the first unit, let $P$ be the pole facing its
left end. If $P$ is triangular, choose its minority index outside
$\{i,j\}$. If the other pole is triangular, choose its minority
index off $i$ and distinct from any index already chosen.
In particular, when both poles are triangular and $i\ne j$,
use the third index at $P$ and $j$ at the other pole.
When $i=j$, the two indices off $i$ are available.
The edge entering the left end of $f$ is then proper, and the
right end is free since the outgoing junction is proper.

If $f$ lies in the initial junction, make its pole end the
minority if that pole is triangular. If the other pole is
triangular, put its minority outside $\{i,j\}$. Deleting $f$
leaves its pole end free, and the other pole enters properly
even on an empty arm. A minority at $i$ can occur only for
$f$ in the initial junction of arm $i$. This arm then has a
unit since $f$ misses the hub of $e$, so that hub stays free.
Thus in all cases both ends of the arm edge $f$ are free after
deletion and the hub of $e$ is free.

For a triangle edge $f$ put
that triangle's minority opposite $f$ and any other minority at
a different index. The hub need no longer be free, since $e$ has
two negative ends and $f$ two positive ends.

If both edges are pendant and their leaves have consecutive
positions, the pendant signing for $e$ gives opposite leaves
and negative hubs. Alternate to cut both leaf edges; only the
free hub of $e$ receives an equality. For opposite positions
choose $i$ among the two affected arms with a unit if possible.
Use the first signing of this proof and make both detached leaves
negative, cancelling the poles. Alternate to cut both leaf edges;
only the free negative hub receives an equality. In the exceptional
case both affected arms are empty and both poles are singletons.
The square vertices adjacent to the old hubs are then new singleton
poles and the other two are new hubs. The two old hubs were each
adjacent to both old poles. They form the left pair of a new
first unit on the third arm, with the old poles as its right pair.

\medskip

\noindent{\it Neither edge is pendant.}
The square $S$ contains no neighbor of a leaf, since such a leaf
would be an end of $e$ or $f$. By our choice of $S$ this holds
for every square of $G$.
In $J$ every nonempty arm ends in two squares through its hub:
each uses the last junction, the last right pair and one vertex
of the last left pair. Both squares must be hit by $e,f$, since
otherwise one survives in $G$ through a neighbor of a leaf. Their
only common edges are the two last junction edges. Thus on each
nonempty arm either a last junction edge is deleted or both
deletions are in the last unit, one at each left vertex.

In the latter case, if the edges are disjoint, the signing of
$J-e$ makes $f$ precisely the internal equality of sign opposite
to the ends of $e$, so the contacts balance. If they meet at a
right vertex $x$, take positive pole majorities, with minorities
at distinct indices off this arm. Start all arms negatively and
continue properly, except that in the last unit give $x$ sign
$-$ and the other right vertex and the hub sign $+$, cutting
the leaf edge. The unit contributes $-2$, cancelling the poles.
Only the positive right vertex agrees with the hub. All contacts
are free and negative; alternate with at most one equality at
$x$, cutting both its attachments if its positions are opposite.

Next let $f$ be a last junction edge and $e$ an earlier arm edge
on the same arm. Use the signing of $J-e$. Both ends of $f$ are
free unless $e=uv$ is inside the last unit, $v$ on the right.
Then $v$ agrees with the hub. If $f$ joins them, deletion frees
both and the rule above applies. Otherwise change the hub and its
leaf to their opposites. This makes the edge at $v$ proper and
both ends of $f$ opposite in sign to those of $e$, as required.

Any remaining arm edge among $e,f$ belongs to a last junction.
Indeed, an earlier edge would be on a nonempty arm, forcing one
of the preceding two cases by the two squares through its hub. The two edges cannot
belong to the same last junction, as we already treated a common hub.
Let $e$ be such an edge on arm $i$. In the signing of $J-e$
alternate on $S$ to cut the attachment at its inner end. We can
still interchange the first signs of the other two arms without
changing the signs at $e$.
If $f$ belongs to another last junction, its ends are free on
deletion whenever its arm has a unit. On an empty arm start
with the majority sign of the pole incident with $f$; deletion
then removes the singleton's only equality or leaves a free
minority corner, and the other pole opposes the hub.
If $f$ is in a triangle of majority sign $s$, we can place the
minority at either index off $i$ by starting that arm with $s$.
When $f$ meets corner $i$ make $f$ the majority edge, freeing
both ends on deletion. Otherwise put the minority at the end
of $f$ whose square position has sign $s$, cutting both attachments.

Finally suppose both edges are triangle edges. In different
triangles put $+$ on both ends of one and $-$ on both ends of
the other, giving each third corner the opposite sign. Start each
arm oppositely to its second corner and continue properly. Initial
equalities meet distinct free corners of the first triangle and
the contacts balance. If $e,f$ lie in one triangle, take the signing of $J-e$.
The ends of $e$ are positive and the third corner is negative,
so the ends of $f$ are opposite. Alternate to cut both
attachments at $f$. Choose as corner $i$ in the construction
the end of $e$ whose position is positive. It is free to receive
the only monochromatic attachment, even if it is the common
corner.
\qed

\section{The six-leaf case}

A \emph{two-leaf branch} comes from a three-leaf template by
deleting a leaf and taking its former neighbor as root. Such a
branch is \emph{allowed} if it is a cherry, or if both poles are
singletons and the deleted leaf was on an empty arm.

\begin{theo}\label{theo12.1}
Let $G$ be a connected loopless multigraph satisfying \eqref{eqn4}
with all degrees in $\{1,3\}$ and exactly six leaves.
Then $G$ is bad if and only if it is a six-leaf template:
three allowed branches joined by their roots to a single vertex
or to distinct corners of a triangle.
\end{theo}

\pf
Sufficiency follows from Proposition~\ref{prop2.3}.
We prove necessity by induction on $|G|$. Let $G$ be bad.
For any nonpendant bridge, complete both sides as in Section~9.
Each side contains a leaf by \eqref{eqn4}, and at least one
completion is bad since solutions combine. By Theorem~\ref{theo9.3}
a bad completion has three or six leaves. For either sign $s$,
we can sign its original side with a free root of sign $s$ and
charge $-s$, cutting every leaf edge. Indeed, take a solution of the
completion with the new leaf soft. This leaf must agree with
the root, since otherwise the completion would have a solution.
Reverse all signs if necessary and delete the leaf. Its deletion
frees the root and subtracts $s$ from the charge.

The bad completion cannot have six leaves. Otherwise replace its
side by a cherry. This preserves \eqref{eqn4} and gives a graph
with three leaves containing a cherry but not itself a claw,
since the bridge was nonpendant. A two-pole template has three
distinct leaf neighbors and hence no cherry, so the new graph
has a solution by Theorem~\ref{theo11.1}. The cherry with its leaf edges cut has
exactly the root and charge described above, so putting the old
side back gives a solution of $G$.

Thus every nonpendant bridge splits the leaves two against four.
We call the two leaves a \emph{pair}. Only the completion of the
\emph{two-leaf side} can be bad, since the other has five leaves.
By Theorem~\ref{theo11.1} the two-leaf side is a two-leaf branch.
These sides are disjoint. Indeed, two bridge cuts have disjoint
sides in some orientation, and two pairs cannot cover all six
leaves, so the two-leaf sides are disjoint or nested.
In the nested case, completing the larger side would leave the
bridge bounding the smaller side nonpendant, impossible in a
three-leaf template by Section~2. In particular each
pair has a unique isolating bridge.

Suppose fewer than three pairs occur. For $G$ simple and square-free
this contradicts Theorem~\ref{theo2.2}, since $T_{10},T_{12}$ have
three pairs. Reducing a double edge or diamond as in Section~9
would give a smaller bad graph, hence three pairs by induction.
As in Section~11, the outside ends are distinct by~\eqref{eqn4}.
All three splits lift, since the two attachments give the same
leaf split as the new edge if it is a bridge. Thus $G$ has an induced square $S$.

Put $H=G-V(S)$. Any connected loopless smoothing $J$ satisfying
\eqref{eqn4} is bad by Lemma~\ref{lem9.2}, hence a six-leaf
template by induction. It keeps all \emph{old} pairs of $G$:
a bridge off $S$ cuts off a side without contacts, and for a
bridge incident with $S$ the new edge at its contact is the
only edge leaving the corresponding component of $H$. Both
types therefore retain their leaf splits. Thus the \emph{new}
pairs partition exactly the previously unpaired leaves. If each component of $H$ has at least
two contacts, Lemma~\ref{lem9.2} gives a smoothing with no new
bridge, impossible. Four components give a solution as in the
joint proof in Section~9.

For contact counts $1+3$ or $1+1+2$, choose leaves $x,y$ in
different components of $H$, one in each one-contact component.
They exist by \eqref{eqn4}. The temporary edge argument of
Section~9 gives a smoothing $J$ as above in which every bridge
isolating a new pair separates $x,y$. Indeed the smoothing of
$G+xy$ preserves its bridge splits by Lemma~\ref{lem9.2}, and
adding $xy$ to $G$ cannot create a bridge. A new split can
therefore arise only on deleting $xy$, so each new pair contains
exactly one of $x,y$. In particular at most two pairs are new.

For $1+3$, at least one of the three pairs in $J$ is old.
Choose $x$ in an old pair and $y$ in the other component of $H$,
and repeat the smoothing with these choices. Every new pair must
then contain $y$, so exactly one pair is new.
It consists of the two leaves unpaired in $G$ and is therefore
independent of the smoothing. Repeating the construction for
arbitrary $x,y$ in different components shows that exactly one
of them belongs to this fixed pair. Fixing $y$ and varying $x$,
and then conversely, shows that the pair consists of all the
leaves of one component. The single attachment of the one-contact
component already gives this $2+4$ split in $G$, a contradiction.

For $1+1+2$, let $X,Y$ be the one-contact components. Each is
a single leaf or contains two or four leaves by the bridge
split just proved. In $J$ they attach to the third
component at $A,B$, respectively, since $J$ is connected.
A bridge of $J$ isolating a new pair must lie inside the third
component. Indeed, bridges inside $X$ or $Y$ and the two new
attachment edges give the same leaf splits as in $G$. Such a
new bridge exists since $G$ has fewer than three pairs. It
separates $x$ and $y$, so it also separates $A$ and $B$,
which are therefore distinct. Its two-leaf side contains one
of $X,Y$ in full, say $X$, and misses $Y$. Thus $X$ is a
single leaf, since two leaves in $X$ would already form an old
pair. Then $Y$ cannot have four leaves,
as its complement would be an old pair containing $X$.
If $Y$ is a leaf, no nonpendant bridge separates $X$ from $Y$:
they are joined through $S$. Hence any old pair containing $Y$
would contain $X$ too, although $X$ is unpaired.
They then lie in distinct new pairs, since each such pair
contains exactly one of them.

Thus $X,Y$ belong to distinct branches of the six-leaf template
$J$. The first contains $A$; if $Y$ is a leaf the second contains
$B$, and otherwise the second is $Y$ itself, with $B$ at the
center. Sign the center with positive majority, using its two
positive corners for the first two branches if triangular.
By the construction in Proposition~\ref{prop2.3}, in an allowed
branch we can give the root either sign $s$, both leaves sign
$-s$ and cut every edge within the branch, obtaining charge $-s$.
Give the first root sign $-$ and delete the leaf $X$. This
removes a positive vertex from a branch of charge one, leaving
charge zero and $A$ free and negative. In particular, if the
branch is a cherry then $A$ is its root and its edge to the
positive center vertex is proper. We now restore $S$.

\begin{itemize}
\item If $Y$ is a leaf, treat its branch as the first, so $B$
is also free and negative. Alternate on $S$, taking the position
at $X$ positive. Give $X,Y$ signs $-,t$, respectively, opposite
their positions, and the third root sign $t$. The only possible
monochromatic attachments are at the distinct free vertices $A,B$.
The total charge is $1-t-1+t=0$.
\item Otherwise delete the edge from the root of $Y$ to $B$.
Give this root sign $+$, the third root sign $-$ and $X$ sign $-$.
The four contacts $A,B$, the root
of $Y$ and $X$ have signs $-,+,+,-$, so all attachments can be
proper. The charge is $1-1+1-1=0$.
\end{itemize}
Only the third root can agree with the center, and it is free
within its branch. Either way we have a solution. This proves
that all six leaves are paired.

Delete the three two-leaf sides, leaving a connected graph $F$.
It is bridgeless since each nonpendant bridge isolates a pair and
each pair has just one such bridge. Unless $F$ is a singleton,
its three attachment vertices $a,b,r$ are distinct: two attachments
at one vertex would leave a bridge into the rest of $F$.
These vertices have degree two and all others degree three.

Assume $F$ is not a singleton. Adding an edge between any two of
$a,b,r$, allowing a parallel edge, gives a shore rooted at the
third. All three shores are rigid. Indeed, recall that each
two-leaf side can be signed with a free root of sign $s$ and charge
$-s$, for either choice of $s$, even before we know that the
branch is allowed. Given a good signing
of $F+ab$, choose the sign of the free root at the branch joined
to $r$ to equal the charge of the shore. Thus the charges cancel.
An equality on the joining edge is possible only for shore charge
$+1$, when $r$ is free by goodness. Delete the added edge $ab$ and
give the other branches free roots of opposite signs, making both
joins proper if $a,b$ differ. If they agree, both are free after
the deletion. The two branch charges cancel, giving a solution of $G$.

By Theorem~\ref{theo10.1} the three shores are of types $L_h,D_h$.
In each, deleting the root leaves a bipartite graph (each layer
adds a path of length three between opposite classes). Thus every
triangle of $F$ contains all three roots. Their degrees then force
$F$ to be that triangle.

If $F$ is triangle-free, the roots are pairwise nonadjacent:
doubling an edge between two would give a nonsimple triangle-free
shore, whereas the only triangle-free rigid shore is $L_0$.
An added edge cannot create a triangle either, since it would
have to contain the third root. Hence all three shores are $L_0$.
In $F+ab$ every vertex is within distance two of $r$ by the
construction of $L_0$. A shortest path from $r$ to $\{a,b\}$
avoids $ab$ and has length two. If its other end is $a$, this
path yields a triangle in $F+ra$ missing $b$, and similarly
for $b$, a contradiction.

Finally, any branch that is not allowed admits a signing with
positive root, charge three and both leaf edges cut. Indeed, in
its completed template use the first signing in the proof of
Theorem~\ref{theo11.1}, with $i$ the arm of the deleted leaf.
The exceptional case is precisely the allowed case, so the root
is positive and contributes one in addition to the two poles.
Give the center positive majority with this branch at a positive
vertex. Use the reversed signing on that branch, and negative
free roots on the others. Only a negative corner can agree with
its branch root, and the charge is $1-3+1+1=0$, a contradiction.
All three branches are therefore allowed.
\qed

\section{Proof of Theorem~\ref{theo1.12}}

We first determine the possible differences between the sizes
of the two color classes in an admissible signing of a graph in
either family. At the same time we determine its deficiency.

\begin{prop}\label{prop13.1}
The possible charges of admissible signings and the deficiencies
of the graphs in $\mathcal F_3$ and $\mathcal F_9$ are as given in
Table~\ref{tab3}. In particular, no graph in either family
has a $2$-bisection or a perfect matching.
\end{prop}

\begin{table}[H]
\centering
\caption{The two families of connected cubic graphs with bridges and no $2$-bisection.}
\label{tab3}
\medskip
\renewcommand{\arraystretch}{1.13}
\begin{tabular}{@{}ccccc@{}}
\hline
Family & Bridges & Minimum order & Charges & Deficiency\\ \hline
$\mathcal F_3$ & $3$ & $22$ & $\{-2,2\}$ & $2$\\
$\mathcal F_9$ & $9$ & $46$ & $\{-4,-2,2,4\}$ & $4$
\\ \hline
\end{tabular}
\end{table}
\pf
Since $|L_h|=7+2h$, replacing a leaf adds at least six vertices.
The smallest three-leaf and six-leaf templates have orders four
and ten, respectively, attained by the claw and $T_{10}$.
This gives the minimum orders in Table~\ref{tab3}.

By Observation~\ref{obs10.2} the replacement of the leaves
preserves the deficiency and carries the attainable charges with
all pendant edges cut to exactly the attainable charges of the
cubic graph. Thus Proposition~\ref{prop2.3} gives the charge
column, and it remains to compute the deficiencies of the templates.

Work in the template before replacing the leaves. Let $Z$ consist
of the center of each claw or cherry in the construction,
all hubs of the two-pole templates (including any hub used as
a branch root), and the left pair of every unit. Do not include
the central vertex or triangle of a six-leaf template.
Every component left after deleting $Z$ is odd: a leaf, an isolated
right vertex of a unit, a pole, or the center of the six-leaf
template. If there are $q$ such components, at least $q-|Z|$
vertices are missed by any matching, since each completely covered
component needs a distinct vertex of $Z$.

Each unit contributes two to both $q$ and $|Z|$. Apart from its
leaves and units, a claw or cherry contributes $-1$ to $q-|Z|$,
as does a two-pole template (two poles and three hubs).
Thus $q-|Z|$ is $3-1=2$ in the first family and $6+1-3=4$ in
the second. To attain the bound, match the two pairs of each unit
to one another, each claw or cherry center to one of its leaves,
and each hub with a leaf to that leaf. A hub used as a branch
root is adjacent to both singleton poles; match it to either one.
These edges match all of $Z$ to distinct components. Taking one
edge in each remaining triangle leaves exactly one vertex in
each untouched component. Indeed, every component reached from
$Z$ by the chosen matching is a singleton, so this matching
misses exactly $q-|Z|$ vertices.
\qed

\bigskip

We are now ready to prove Theorem~\ref{theo1.12}.

\bigskip

\noindent\textit{Proof of Theorem~\ref{theo1.12}.}
The Petersen graph has no $2$-bisection by Theorem~\ref{theo2.2}.
By Theorem~\ref{theo9.1} and Proposition~\ref{prop13.1}, it remains
to show that a connected cubic graph $G$ with a bridge but without
a $2$-bisection belongs to $\mathcal F_3\cup\mathcal F_9$.
Every end block is a simple shore: the only degree lost on
deleting the bridges is one at the root, and every remaining
edge lies on a cycle within the block. Replace the end blocks
by leaves, obtaining $G_0$ satisfying \eqref{eqn4} with at least
two leaves. For a single bridge this gives $K_2$.

By Section~10, every end block has an admissible signing balanced
off its root. To lift a solution of $G_0$, give each root the sign
of the leaf it replaces, reversing the signing of its block if
necessary. This preserves the charge and cuts every restored
bridge incident with an end block, even when $G_0=K_2$.

Thus $G_0$ is bad, so it is not $K_2$. Since $G_0$ satisfies
\eqref{eqn4}, Theorem~\ref{theo9.3}(2) gives exactly three or
six leaves. Fix any one of them. By Theorem~\ref{theo9.3}(1)
there is a solution with this leaf soft. Its edge must be
monochromatic, as otherwise it would solve $G_0$. Take both ends
positive; deleting the leaf leaves its neighbor free. If the corresponding
shore were not rigid, the substitution described in Section~10
would contribute one and preserve admissibility at this edge.
Lifting all other leaves as before would solve $G$. Hence every
end block is rigid.
Since the end blocks are simple, Theorem~\ref{theo10.1} forces
each to be an $L_h$. If $G_0$ has three leaves,
Theorem~\ref{theo11.1} gives a three-leaf template and hence
$G\in\mathcal F_3$. If it has six leaves, Theorem~\ref{theo12.1}
gives a six-leaf template and hence $G\in\mathcal F_9$.
\qed

\bigskip

We finish this section by showing how to recover the parameters in
the two constructions. In particular, the description in
Theorem~\ref{theo1.12} does not require a search over bisections.

\begin{coro}\label{coro13.2}
For a graph in either family the construction can be recovered from
the graph, uniquely up to permutations of the three arms, exchange
of the two poles, and the analogous symmetries at the center and
inside each branch.
\end{coro}

\pf
The bridge tree identifies the end blocks, and each order
$|L_h|=7+2h$ determines $h$. Keep these indices as leaf labels
in the reduced graph. Its three or six leaves distinguish the
families. In the latter case the three nonpendant bridges identify
the center and its branches. Complete each branch with a marked
leaf at its root. It remains to recover a three-leaf template,
and the claw is immediate.

In a two-pole template let $d_{ij}$ be the distance between the
neighbors $z_i,z_j$ of leaves $i,j$. Write $\epsilon=1$ if both
poles are triangles and $\epsilon=0$ otherwise. Then
\begin{align*}
 d_{ij}=2(m_i+m_j)+2+\epsilon \qquad (i\ne j).
\end{align*}
Indeed, a shortest path from $z_i$ to $z_j$ must pass through
a pole, since deleting both poles separates the arms. Before its
first pole it uses at least $m_i+1$ junction edges and one edge in
each of the $m_i$ units. Similarly, after its last pole it uses
at least $2m_j+1$ edges. Both bounds are attained by following tracks to a common
pole. If a singleton pole is available, choose it so that the
tracks meet. If both poles are triangles, the first and last
pole vertices are distinct because they have different arm
indices. One additional edge is then necessary, and an edge
of the chosen triangle suffices. Thus parity gives
$\epsilon$, and for distinct $i,j,k$,
\begin{align*}
 4m_i=d_{ij}+d_{ik}-d_{jk}-2-\epsilon.
\end{align*}
The template order $8+2t+4\sum_i m_i$ now determines the number
$t$ of triangular poles. There is no choice of track order to
record, since either pair in a unit can be interchanged.
For recognition, first check that each end block $H$ has order
$7+2h$ for some integer $h\geq 0$ and that $H$, rooted at its
unique vertex of degree two, is isomorphic as a rooted graph to
$L_h$. Then reject invalid parameters and compare the
reconstructed template with the given one, respecting leaf labels
and requiring any marked leaf to be on an empty arm between two
singleton poles in the two-pole case.
\qed

\bigskip

By Corollary~\ref{coro13.2}, it suffices to count the choices of
parameters up to the indicated symmetries. The smallest graph
in the first family has order
$22$ and is unique, with three copies of $L_0$ at one vertex.
The smallest in the second family has order $46$ and is also
unique. The two families cannot intersect.
The orders in the claw and two-pole constructions
are, respectively,
\begin{align*}
 22+2\sum_{i=1}^3 h_i,\qquad
 26+2t+4\sum_{i=1}^3 m_i+2\sum_{i=1}^3 h_i,
\end{align*}
where $t$ is the number of triangular poles, $m_i$ is the number of units on arm $i$ and $L_{h_i}$ replaces its leaf.
For $n=22,24,26,28,30,32$, respectively, the numbers of graphs of
order $n$ are $1,1,3,5,9,14$
up to isomorphism, in agreement with the enumeration of Abreu et al.~\cite{AGLM19}. Indeed the claw contributes the partitions of
$(n-22)/2$ into at most three parts. For each $t=0,1,2$ the
two-pole construction uses multisets of three pairs $(m_i,h_i)$
with $\sum_i(2m_i+h_i)=(n-26)/2-t$. For right sides
$0,1,2,3$ the multiset counts are $1,1,3,5$: the choices with
all $m_i=0$ contribute $1,1,2,3$ by partitions, and at most one
$m_i$ can be nonzero. It must then equal one, giving one extra
choice for sum two and two for sum three, according as the unit
and the nonzero $h_i$ occur on the same arm or on different arms.

\section{Isomorphic bisections}

We apply Theorem~\ref{theo1.12} to determine $B^*(G)$.
The key step is to obtain a strong $3$-bisection for every graph
in $\mathcal F_3\cup\mathcal F_9$.

\bigskip

\noindent\textit{Proof of Theorem~\ref{theo1.4}.}
If $G$ admits a $2$-bisection, then~\eqref{eqn1} gives the conclusion
with $c=0$. Otherwise, since $G$ is not the Petersen graph,
Theorem~\ref{theo1.12} gives $G\in\mathcal F_3\cup\mathcal F_9$.
We shall obtain $c=1$ by changing the signs in just two end blocks.

By Proposition~\ref{prop2.3}, take an admissible signing of the
template of charge two cutting all pendant edges, with two positive
leaves $\ell_1,\ell_2$ such that the neighbor $z$ of $\ell_1$ is
free. At every other leaf use Observation~\ref{obs10.2}. Write
$r_i$ for the root replacing $\ell_i$.

\begin{figure}[ht]
\begin{center}
\includegraphics[scale=0.95]{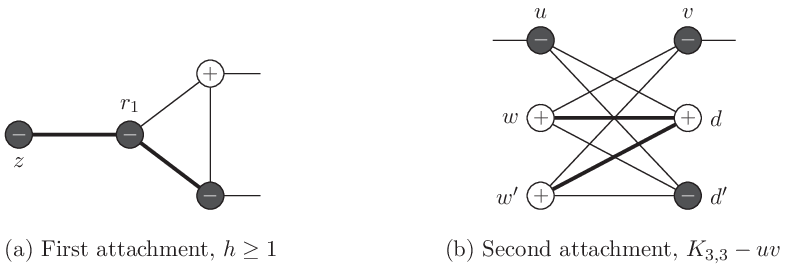}
\caption{The two paths of order three are drawn in bold.
In (a) $r_1$ is the root of the first block and $z$ its neighbor outside the block.
The two short lines in (b) lead towards the root.}
\label{fig7}
\end{center}
\end{figure}

In the first block sign the graph minus $r_1$ properly, as in
Observation~\ref{obs10.2}, but give $r_1$ sign $-$. This subtracts
two from the charge. The two internal neighbors of $r_1$ have
opposite signs and are free before $r_1$ is restored. Thus $z,r_1$
and its negative internal neighbor form a negative $P_3$
(see Figure~\ref{fig7}(a)).

Give $r_2$ sign $+$. In the copy of $K_{3,3}-uv$ with classes
$\{u,w,w'\},\{v,d,d'\}$ give positive signs to $w,w',d$ only
(see Figure~\ref{fig7}(b)). This gives a positive path $wdw'$,
the negative edge $ud'$ and the isolated negative vertex $v$.
If there is no layer, both edges to $r_2$ are proper. Otherwise
give the first layer vertices at $u,v$ signs $+,-$, respectively,
and continue with proper edges between successive layers.
Each layer thus has opposite signs. The first layer creates
exactly one equality towards the core, at $v$, which was isolated.
Only the positive vertex of the last layer agrees with $r_2$.
Even with one layer these two edges meet different vertices,
since it is the negative vertex that agrees with $v$. Every layer is balanced, so the block
contributes one, as did $\ell_2$. The bridge at $r_2$ is proper
even if both leaves had neighbor $z$.

The total charge is now $2-2=0$. The two displayed paths are
components, since the only restored bridge with equal ends is
$zr_1$ and $z$ was free. All other monochromatic components
have order at most two. By~\eqref{eqn1} the two classes induce
the same number of edges. Subtracting the two edges of one
$P_3$ in each class gives equal numbers of isolated edges, and
the equality of the class sizes then gives equal numbers of
isolated vertices.
\qed

\vspace{15pt}

\noindent\textit{Proof of Corollary~\ref{coro1.13}.}
Counting the edges from either class shows that a cubic bipartite
graph has equal classes. Thus $B^*(G)=1$ exactly in the bipartite
case. Otherwise every $2$-bisection is strong by~\eqref{eqn1},
so Theorem~\ref{theo1.12} gives the second case. In
$\mathcal F_3\cup\mathcal F_9$ the same theorem gives the lower
bound three, attained by Theorem~\ref{theo1.4}. For the Petersen
graph $B^*(G)=4$ by Abreu et al.~\cite{AGLM19} and Solganik et al.~\cite{SYMIS26}.
\qed

\bigskip
\bigskip

{\bf Acknowledgements.}
This work was supported by the National Natural Science Foundation of China (No. 12171239).

\section*{Declaration of Generative AI Use}
\noindent During the preparation of this work, the author used ChatGPT to discuss proof strategies,
check proofs, and improve the language and readability of the manuscript.
The author takes full responsibility for the accuracy and integrity of the work.

\end{document}